\documentclass[onefignum,onetabnum]{siamart251216}
\ifdefined\pdfminorversion\pdfminorversion=7\relax\fi

\usepackage{amsfonts,amssymb}
\usepackage{graphicx}
\usepackage{booktabs}
\usepackage{bm}
\usepackage{mathrsfs}
\usepackage{algpseudocode}
\usepackage[caption=false]{subfig}

\newsiamthm{assumption}{Assumption}
\newtheorem{remark}{Remark}
\crefname{assumption}{Assumption}{Assumptions}
\crefname{theorem}{Theorem}{Theorems}

\newcommand{\m}{\text{\textbf{-}}}                 

\title{Asymptotic-Recovery-Enriched Fourier Spectral Methods for the
Schr\"{o}dinger Equation with Point Singularities}

\newcommand{\sameaffiliation}{\footnotemark[\value{footnote}]}

\author{Yanjie Li\thanks{CAPT, LMAM and School of Mathematical Sciences,
Peking University, Beijing 100871, China
(\email{2401110048@stu.pku.edu.cn}, \email{sihong@math.pku.edu.cn}).}
\and Sihong Shao\sameaffiliation}

\headers{Asymptotic-recovery-enriched Fourier spectral method}
{Y. Li and S. Shao}

\begin{document}
\maketitle

\begin{abstract}
In this paper, we propose asymptotic-recovery-enriched Fourier
spectral method (AREFSM) for the periodic Schr\"odinger eigenvalue
problem with potentials exhibiting isolated point singularities.
The proposed method dramatically improves the accuracy of the
standard Fourier spectral method (FSM) by augmenting the truncated
Fourier space with only a few asymptotic-recovery (AR) functions that capture
the dominant high-frequency behavior of the eigenfunctions.
To characterize the accuracy of AREFSM, we develop a framework based on the
regularity spaces induced by the Schr\"odinger operator and
establish an asymptotic decomposition of the eigenfunctions in arbitrary order $r$. We prove that an admissible AR space of order $r$ improves
the convergence orders of the standard FSM by $r$ for eigenfunctions
in the $H^1$ norm and by $2r$ for eigenvalues. Moreover, the super-convergence order $b$ of FSM is also preserved in AREFSM.
For the one-dimensional Dirac delta and three-dimensional Coulomb
potentials, we explicitly construct the AR spaces of arbitrary
order whose analytical Fourier representations enable efficient
implementation. For a fixed recovery order r, the additional computational
cost per iteration remains modest compared with that of the fast
Fourier transform.
Numerical experiments for Dirac delta and Coulomb potentials
confirm the theoretical predictions and demonstrate the substantial
accuracy gains achieved with only a few additional basis functions.
\end{abstract}

\section{Introduction}
Spectral methods are widely used for the numerical solution of
partial differential equations owing to their high-order accuracy. 
In particular, for sufficiently smooth periodic solutions, Fourier spectral methods (FSM) achieve spectral
convergence while allowing efficient implementation via the fast Fourier transform. 
However, their accuracy deteriorates substantially when the underlying solutions exhibit limited
regularity, commonly known as the Gibbs phenomenon. 
Developing efficient spectral methods that retain high-order accuracy for solutions of limited regularity remains a challenge in numerical analysis.

In this paper, we consider a representative example of practical
importance, namely the periodic Schr\"odinger eigenvalue problem
with isolated point singularities in the potential.
For instance, Coulomb singularities at the nuclei induce
cusp-like behavior in the eigenfunctions, leading to slow
algebraic decay of their Fourier coefficients.
The resulting loss of spectral accuracy is particularly
pronounced in electronic structure calculations, where the
FSM is commonly referred to as the plane-wave method.
Several approaches have been developed to overcome this limitation.
Pseudopotential methods
\cite{troullier1991PP,kresse1994PP,ramer1999PP,hamann2013PP}
replace the singular Coulomb potential near each nucleus with
a smoother effective potential.
The linearized augmented plane-wave method \cite{madsen2001LAPW,blugel2006LAPW} and the projector augmented-wave
method \cite{blochl1994PAW,kresse1999PAW} combine a global plane-wave representation with an atom-centered description of the wave
functions near the nuclei. 
In many-electron systems, explicitly correlated methods \cite{shiozaki2009EC,ten2012EC,kong2012EC,hattig2012EC} 
incorporate the interelectronic distance directly into the approximation space to capture the cusp behavior at electron coalescence.

More generally, several approaches have been developed to
mitigate the effects of limited regularity on the convergence
of spectral methods.
Spectral filtering methods
\cite{vandeven1991filters,gottlieb1997gibbs} suppress Gibbs
oscillations by selectively damping high-frequency Fourier
coefficients, thereby recovering high-order accuracy away from
singularities.
Reprojection methods \cite{gottlieb1997gibbs,gelb2006robust}
seek to restore spectral accuracy by re-expanding the Fourier
approximation in a more suitable basis, such as Gegenbauer
polynomials, over subdomains where the solution is smooth.
Another promising approach is to reconstruct the high-frequency
components by exploiting the underlying structure of the solution.
Representative examples include algebraic reconstruction methods
for piecewise smooth functions
\cite{batenkov2012algebraic,levinov2025algebraic}, which exploit
the relationship between singularities and Fourier asymptotics,
as well as \mbox{high-frequency} recovery techniques for time-dependent
problems \cite{cao2025numerical,cao2026resonance}, which allow
the high-frequency components to evolve over larger time steps
than their low-frequency counterparts.

In our previous work~\cite{li2026asymptoticrecoveryfourierspectral},
we established the optimal convergence orders of the FSM for
the Schr\"odinger eigenvalue problem with $V\in H^s$ and
$s>\max\{d/2-2,-1\}$, namely $s+1$ for eigenfunctions in the
$H^1$ norm and $2s+2$ for eigenvalues.
For potentials with isolated point singularities, we further
developed the asymptotic-recovery (AR) technique to reconstruct
the first two terms in the high-frequency asymptotic expansion
of the Fourier coefficients of the eigenfunctions.
Building on the same idea of approximating high-frequency Fourier coefficients
 by the leading terms of their asymptotic expansions, we propose in this paper the AR-enriched Fourier spectral methods (AREFSM).

From an algorithmic perspective, AREFSM incorporates the
AR functions directly into the Galerkin space. 
The resulting Galerkin eigenvalue problem simultaneously
determines the retained Fourier coefficients and the amplitudes
of the AR functions that recover the high-frequency components. 
For the one-dimensional Dirac delta potential and three-dimensional Coulomb
potential, we explicitly construct AR spaces of
arbitrary order whose analytical Fourier representations
enable efficient matrix assembly. The computational cost per
iteration scales as $O(N^d\log N+N^d\dim\mathscr{A}_r)$,
retaining the complexity of the standard FSM for
a fixed recovery order $r$.
From a theoretical perspective, we develop a framework based
on operator-induced regularity spaces to characterize the
singular structure of eigenfunctions. For potentials with
point singularities, we extend the AR expansion from
$r\leq 2$ to arbitrary orders $r\in\mathbb{N}$, yielding a
regular remainder in $H^{s+2+r}$. Consequently, AREFSM achieves
convergence orders of $s+1+r$ for eigenfunctions in the $H^1$
norm and $2s+2+2r$ for eigenvalues, while preserving the
additional super-convergence order $b$ of FSM.

\suppressfloats[t]
\subsection{Sketch of AREFSM}

\begin{figure}[t]
\centering
\subfloat[FSM approximation]{\label{fig:1a}
\includegraphics[width=0.45\linewidth]{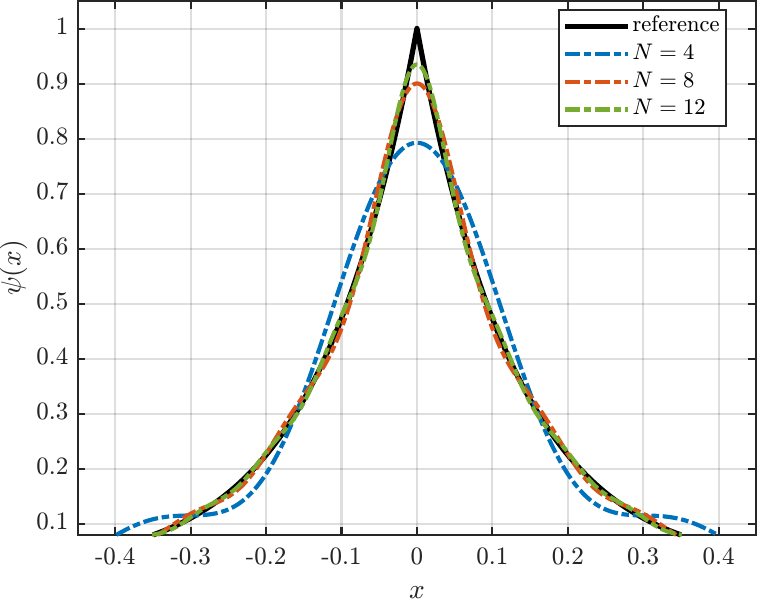}}\quad
\subfloat[AREFSM approximation]{\label{fig:1b}
\includegraphics[width=0.45\linewidth]{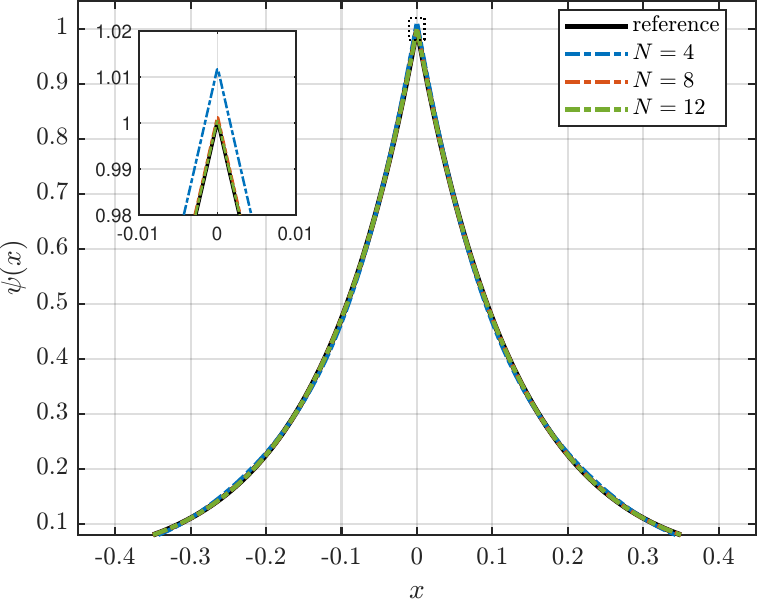}}
\caption{
Comparison of numerical eigenfunction approximations for the
one-dimensional Schr\"odinger equation with a Dirac delta potential
$V(x)=-15\delta(x)$.
(a) FSM approximation
$\psi_{\mathrm{num}}=\mathcal{P}_N\psi$.
(b) AREFSM approximation
$\psi_{\mathrm{num}}=\mathcal{P}_N\psi+
\beta(I-\mathcal{P}_N)\Phi$, where $\beta=-\alpha\psi(x_0)/(4\pi^2)$.
The AR enrichment accurately recovers the cusp behavior at the singular point.
}
\label{fig:01}
\end{figure}

The key insight underlying the AREFSM is the correspondence between the local singular behavior of eigenfunctions in physical space and the asymptotic structure of their Fourier coefficients at high frequencies. To illustrate this correspondence, consider the one-dimensional Schrödinger equation with a Dirac delta potential $V(x)=\alpha\delta(x)$. The eigenfunction satisfies a cusp condition at the singular point $x_0=0$, which manifests itself as a characteristic asymptotic pattern in its Fourier coefficients,
\begin{equation}
[\psi'](x_0)=\alpha\psi(x_0)
\quad \Longleftrightarrow \quad
\hat{\psi}_k=\frac{-\alpha\psi(x_0)}{4\pi^2 k^2}+O(|k|^{-3}),\quad |k|\to\infty,
\end{equation}
where $[\psi']$ denotes the derivative jump of $\psi$. 
To capture the leading-order decay of the Fourier coefficients of the eigenfunction, we choose an AR function $\Phi$ with $\widehat{\Phi}_k=k^{-2}$ for $k\neq 0$. As illustrated in Figure~\ref{fig:01}, this simple recovery significantly improves the approximation.

More generally, for potentials with point singularities, we construct an AR space $\mathscr{A}_r$ of order $r\in\mathbb{N}$ to capture the high-frequency asymptotic structure of the eigenfunctions, leaving a remainder with higher Sobolev regularity that admits higher-order Fourier approximation.
We then apply the Galerkin method in the AR-enriched space
$\mathscr{Y}_{N,r}:=\mathscr{X}_N+\mathscr{A}_r$, where
$\mathscr{X}_N$ denotes the truncated Fourier space.

The efficiency of AREFSM stems from two key features.
First, explicit expressions for the AR functions in both physical and Fourier space enable an efficient implementation with a computational cost of $O(N^d\log N+N^d\dim\mathscr{A}_r)$ per iteration. Thus, for fixed $r$, AREFSM incurs only modest computational overhead compared with the standard FSM.
Second, a small number of A functions can capture the dominant high-frequency behavior of the eigenfunctions, leaving a smoother remainder that admits higher-order Fourier approximation. Indeed, for a single point singularity, an admissible AR space of order $r$ can be chosen with $\dim\mathscr{A}_r\leq\binom{r+d-1}{d}$, independently of $N$. The resulting improvements in the convergence orders of both eigenfunctions and eigenvalues are established in the following
theorem.
\begin{theorem}[Convergence of AREFSM, simplified version] 
\label{thm:AREFSM_intro} AREFSM with an
admissible AR space of order $r$ achieves
\begin{equation}
\begin{aligned}
    |\lambda_n^N-\lambda_n|
    &\lesssim N^{-(2s+2+2r)},\\
    \|\psi_n^N-\psi_n\|_{H^1}
    &\lesssim N^{-(s+1+r)},\\
    \|\mathcal{P}_N(\psi_n^N-\psi_n)\|_{H^1}
    &\lesssim N^{-(s+1+r+b)},
\end{aligned}
\end{equation}
with $s$ as in Assumption~\ref{ass:point_singularity} and
$b:=\min\{2,s+1,(s+2-d/2)^{\m}\}>0$.
\end{theorem}

The precise statement and assumptions are given in
Theorem~\ref{thm:AREFSM_convergence} of
Section~\ref{sec:theoretic}.

\begin{table}[!htbp]
\centering
\footnotesize
\caption{Theoretical convergence orders of AREFSM 
for Dirac delta and Coulomb potentials, where $a^\m $ denotes
$a-\varepsilon$ for arbitrarily small $\varepsilon>0$.}
\label{tab:AREFSM_convergence}
\begin{tabular}{@{}cccc@{\qquad}cccc@{}}
\toprule
\multicolumn{4}{c}{\textbf{1D Dirac delta}}
& \multicolumn{4}{c}{\textbf{3D Coulomb}} \\
\cmidrule(r){1-4}\cmidrule(l){5-8}
$r$ & $\dim\mathscr{A}_r$ & $H^1$ & Energy
& $r$ & $\dim\mathscr{A}_r$ & $H^1$ & Energy \\
\midrule
$0$ & $0$ & $0.5^{\m}$ & $1^{\m}$
& $0$ & $0$ & $1.5^{\m}$ & $3^{\m}$ \\
$2$ & $1$ & $2.5^{\m}$ & $5^{\m}$
& $1$ & $1$ & $2.5^{\m}$ & $5^{\m}$ \\
$4$ & $3$ & $4.5^{\m}$ & $9^{\m}$
& $2$ & $4$ & $3.5^{\m}$ & $7^{\m}$ \\
\bottomrule
\end{tabular}
\end{table}
Compared with the standard FSM, AREFSM improves the convergence orders
of eigenfunctions in the $H^1$ norm and eigenvalues by $r$ and $2r$,
respectively. Moreover, the additional super-convergence order $b$ for FSM \cite{li2026asymptoticrecoveryfourierspectral} is also preserved in AREFSM.
As summarized in Table~\ref{tab:AREFSM_convergence}, AREFSM improves
the eigenvalue convergence order from $1^{\m}$ to $9^{\m}$ for
Dirac delta potentials and from $3^{\m}$ to $7^{\m}$ for Coulomb
potentials, with only three and four additional basis functions
per singularity, respectively. For both potentials, this framework enables arbitrarily high algebraic convergence orders, which can be further enhanced by post-processing.

\subsection{Organization}
The remainder of this paper is organized as follows.
Section~\ref{sec:notation} formulates the Schr\"odinger eigenvalue
problem and introduces the notation used throughout the paper.
It also defines the point-singular Sobolev space and describes
the construction of the AR spaces.
Section~\ref{sec:method} presents the detailed formulation and implementation of AREFSM, while Section~\ref{sec:numerical} presents numerical experiments to assess the accuracy
and efficiency of AREFSM.
Section~\ref{sec:theoretic} develops the theoretical framework for
the construction of AR spaces and the convergence analysis
of AREFSM, with detailed proofs deferred to the appendices.
Finally, Section~\ref{sec:conclusion} summarizes the main findings and provides an outlook on future work. 

\section{Problem and Notation}
\label{sec:notation}

Let $\Omega=[0,1]^d$. Consider the periodic Schr\"odinger operator
\begin{equation}
\label{eq:hamiltonian}
    \mathcal{H}:=\mathcal{T}+\mathcal{V}
    =-\nabla_{\bm{x}}^2+V(\bm{x}),
\end{equation}
where $\mathcal{T}$ is the kinetic energy operator and $\mathcal{V}$
denotes multiplication by the real-valued periodic potential $V$.
We seek eigenpairs $(\lambda_n,\psi_n)\in\mathbb{R}\times H^1$
satisfying
\begin{equation}
\label{eq:eigenproblem}
    \langle\phi,\mathcal{H}\psi_n\rangle
    =\lambda_n\langle\phi,\psi_n\rangle,
    \qquad \forall\,\phi\in H^1,
\end{equation}
where the eigenvalues are arranged in nondecreasing order,
counted with multiplicity. Here, $\langle\cdot,\cdot\rangle$
denotes the $L^2(\Omega)$ inner product.
For $s\in\mathbb{R}$, we denote by $H^s$ the periodic Sobolev
space equipped with the norm
\begin{equation}
\label{eq:sobolev}
    \|\psi\|_{H^s}^2
    :=\sum_{\bm{k}\in\mathbb{Z}^d}
    (4\pi^2|\bm{k}|^2+1)^s|\hat{\psi}_{\bm{k}}|^2,
    \qquad
    \hat{\psi}_{\bm{k}}:=\langle e_{\bm{k}},\psi\rangle,
\end{equation}
where $e_{\bm{k}}(\bm{x})=e^{2\pi i\bm{k}\cdot\bm{x}}$.
For $N\in\mathbb{N}^+$, we define the Fourier index set and
the associated truncated Fourier space by
\begin{equation}
\label{eq:truncation-space}
    \mathscr{X}_N
    :=\operatorname{span}\{e_{\bm{k}}:|\bm{k}|_{\infty}\leq N\}.
\end{equation}
Let $\mathcal{P}_N$ denote the $L^2$-orthogonal projection onto
$\mathscr{X}_N$ and set $\mathcal{P}_N^\perp:=I-\mathcal{P}_N$.

Throughout this paper, we write $A\lesssim B$ if $A\leq CB$ for some constant $C$ independent
of $N$ and the functions involved. The notation $a^{\m}$ stands
for $a-\varepsilon$ with arbitrarily small $\varepsilon>0$.

\subsection{Potentials with point singularities}
\label{sec:singular-potential}

To characterize the local structure of point singularities,
we recall the point-singular Sobolev space introduced in
\cite{li2026asymptoticrecoveryfourierspectral}, which quantifies
the gain in Sobolev regularity under multiplication by coordinate
monomials.

\begin{definition}[Periodic point-singular Sobolev space]
\label{def:psh}
Let $s\in\mathbb{R}$ and $r\in\mathbb{N}$. A periodic
distribution $V$ belongs to $PSH^{s,r}$ if it admits a
compactly supported representative $V_{\mathrm{lc}}$ on
$\mathbb{R}^d$ satisfying
\begin{equation}
\label{eq:psh}
    V(\bm{x})
    =\sum_{\bm{n}\in\mathbb{Z}^d}
    V_{\mathrm{lc}}(\bm{x}+\bm{n}),
    \qquad
    \bm{x}^{\bm{\alpha}}V_{\mathrm{lc}}
    \in H^{s+|\bm{\alpha}|}(\mathbb{R}^d),
    \quad |\bm{\alpha}|\leq r.
\end{equation}
\end{definition}

Representative examples include the one-dimensional Dirac delta
potential $\gamma\delta(x)$, the three-dimensional Coulomb
potential $\gamma/|\bm{x}|$, and the two-dimensional logarithmic
potential $\gamma\log|\bm{x}|$. Their localized periodic profiles
belong to $PSH^{s,r}$ for arbitrary $r$, with
$s=(-0.5)^{\m}$, $0.5^{\m}$, and $1^{\m}$, respectively.
Long-range interactions can be treated through the Ewald
decomposition~\cite{toukmaji1996ewald}, which separates the
singular short-range contribution from a smooth background.

In general, we allow the potential $V$ to possess multiple isolated
point singularities under the following assumption.
\begin{assumption}
\label{ass:point_singularity}
Let $s>\max\{d/2-2,-1\}$ and $r\in\mathbb{N}$. The potential $V$
admits the decomposition
\begin{equation}
    V(\bm{x})=W(\bm{x})
    +\sum_{p=1}^{n_p}V_p(\bm{x}-\bm{x}_p),
\end{equation}
where $W\in C^\infty(\Omega)$ is periodic, $V_p\in PSH^{s,r}$, and
$\{\bm{x}_p\}_{p=1}^{n_p}$ are distinct points in $\Omega$.
\end{assumption}

\subsection{AR spaces}
\label{sec:ae-spaces}

The limited Sobolev regularity of eigenfunctions induced by point singularities restricts the convergence order of the standard FSM.
To overcome this limitation, we seek to isolate the singular components of the eigenfunctions, leaving a smoother remainder that admits higher-order Fourier approximation. Specifically, we aim to construct a finite-dimensional AR space $\mathscr{A}_r$ of order $r\in\mathbb{N}$ such that every eigenfunction $\psi$ of $\mathcal{H}$ admits a decomposition
\begin{equation}
    \psi=\phi+w,\qquad
    \phi\in\mathscr{A}_r,\quad w\in H^{s+2+r}.
\end{equation}

We now present explicit constructions of $\mathscr{A}_r$ for the
one-dimensional Dirac delta and three-dimensional Coulomb potentials.
The admissibility of these spaces is verified
in Appendix~\ref{app:ae-model-check} using Lemma~\ref{thm:admissibility}.
For simplicity, we only consider one singularity located at the
origin. For multiple isolated singularities, we simply construct the 
AR space $\mathscr{A}_{r,p}$ associated with each singular
point $\bm{x}_p$ by translation and set
\begin{equation}\label{eq:ae-model-trial}
    \mathscr{A}_r=\sum_{p=1}^{n_p}\mathscr{A}_{r,p}.
\end{equation}

\subsubsection*{One-dimensional Dirac delta potential}

Let $V(x)=W(x)+\gamma\delta(x)$ with $\gamma\in\mathbb R$.
The high-frequency behavior of the Fourier coefficients of an
eigenfunction is governed by its derivative jumps at the origin.
In particular, a jump in the $j$-th derivative contributes a term
of order $k^{-(j+1)}$ to $\hat\psi_k$.

To capture the leading $k^{-2}$ term, we introduce the mean-zero
periodic function $\Phi_0$ with $\widehat{\Phi}_{0,k}=k^{-2}$
for $k\ne0$. Its Fourier series sums to
\begin{equation}\label{eq:ae-delta-real}
 \Phi_0(x)=2\pi^2\bigl(x^2-|x|+1/6\bigr),\qquad |x|\leq 1/2.
\end{equation}
We construct the AR space
\begin{equation}\label{eq:ae-model-delta}
 \mathscr A_r=\operatorname{span}\{\phi_j:0\leq j<r,\ j\ne1\},
 \qquad \phi_j=\Phi_0 S_j,\qquad S_j(x)=\sin^j(2\pi x).
\end{equation}
Since $\sin(2\pi x)=(e_1(x)-e_{-1}(x))/(2i)$, we have, for $|k|>j$,
\[
 \widehat{(\Phi_0 S_j)}_k
 =\frac{1}{(2i)^j}\sum_{\ell=0}^j
   \frac{(-1)^\ell\binom{j}{\ell}}{(k-j+2\ell)^2}
 =\frac{(-i)^j(j+1)!}{k^{j+2}}+O(|k|^{-(j+4)}).
\]
Thus $\Phi_0 S_j$ captures the term of order $|k|^{-(j+2)}$.
We exclude $j=1$ because $\psi''$ has no jump at the origin.

\subsubsection*{Three-dimensional Coulomb potential}

Let $V(\bm{x})=W(\bm{x})+\gamma V_{\mathrm{Coulomb}}(\bm{x})$
with $\gamma\in\mathbb{R}$, where the periodic Coulomb potential
is defined by
\begin{equation}\label{eq:ae-model-coulomb}
    \widehat{V}_{\mathrm{Coulomb},\bm{k}}
    =
    \begin{cases}
        -(\pi|\bm{k}|^2)^{-1}, & \bm{k}\neq\bm{0},\\
        -\pi/2, & \bm{k}=\bm{0}.
    \end{cases}
\end{equation}
Motivated by the leading-order $|\bm{k}|^{-4}$ decay of the
Fourier coefficients of the eigenfunctions, we introduce the
periodic function $\Phi_0$ defined by
\begin{equation}
    \widehat{\Phi}_{0,\bm{k}}
    =
    \begin{cases}
        |\bm{k}|^{-4}, & \bm{k}\neq\bm{0},\\
        0, & \bm{k}=\bm{0}.
    \end{cases}
\end{equation}
Near the origin, $\Phi_0(\bm{x})+2\pi^3|\bm{x}|$ is smooth,
as shown in Appendix~\ref{app:ae-model-check}. To capture higher-order
singular terms, we multiply $\Phi_0$ by trigonometric polynomials,
\begin{equation}\label{eq:ae-model-sine}
    \mathscr{A}_r
    :=\operatorname{span}
    \left\{
        \phi_{\bm{\alpha}}:
        |\bm{\alpha}|<r
    \right\},
    \quad
    \phi_{\bm\alpha}=\Phi_0 S_{\bm\alpha},
    \quad
    \dim\mathscr{A}_r=\binom{r+2}{3},
\end{equation}
where $S_{\bm{\alpha}}(\bm{x})
:=\prod_{\nu=1}^{3}\sin^{\alpha_\nu}(2\pi x_\nu)$.
The Fourier coefficients of these basis functions can be
efficiently evaluated through successive shifts of the Fourier
indices.

\section{Implementation of AREFSM}
\label{sec:method}
Let $\{\phi_{\bm\alpha}\}_{\bm\alpha}$ be the basis of $\mathscr A_r$ given in
Section~\ref{sec:ae-spaces} and let $m=\dim\mathscr A_r$.
In one dimension the index $\bm\alpha$ reduces to $j$.
For several centers we suppress the center index $p$ in
$\phi_{p,\bm\alpha}(\bm x)=\phi_{\bm\alpha}(\bm x-\bm x_p)$
unless needed. We seek
$(\lambda^N,\psi^N)\in\mathbb R\times\mathscr Y_{N,r}$ with $\psi^N\ne0$ such that
\begin{equation}\label{eq:ae-discrete}
  \langle v,\mathcal H\psi^N\rangle
  =\lambda^N\langle v,\psi^N\rangle
  \qquad \forall\,v\in\mathscr Y_{N,r},
\end{equation}
where $\mathscr Y_{N,r}=\mathscr X_N+\mathscr A_r$.
Since $\mathcal P_N\phi_{\bm\alpha}\in\mathscr X_N$, we can write
\begin{equation}\label{eq:ae-tail-space}
  \mathscr Y_{N,r}
  =\mathscr X_N\oplus\mathcal P_N^\perp\mathscr A_r,\qquad
  \psi^N=\sum_{|\bm k|_\infty\leq N}c_{\bm k}e_{\bm k}
         +\sum_{\bm\alpha} b_{\bm\alpha}\mathcal P_N^\perp\phi_{\bm\alpha}.
\end{equation}
Thus $\bm c$ contains the retained Fourier coefficients, while
$\bm b$ specifies all coefficients beyond the cutoff.
Testing \eqref{eq:ae-discrete} against $e_{\bm k}$ and
$\mathcal P_N^\perp\phi_{\bm\beta}$ gives
\begin{equation}\label{eq:ae-block-projected}
 \begin{pmatrix}T_N+V_N&B_\perp\\ B_\perp^*&H_\perp\end{pmatrix}
 \binom{\bm c}{\bm b}
 =\lambda^N
 \begin{pmatrix}I&0\\0&G_\perp\end{pmatrix}
 \binom{\bm c}{\bm b},
\end{equation}
where $T_N$ is diagonal with $(T_N)_{\bm k,\bm k}=4\pi^2|\bm k|^2$,
$(V_N)_{\bm k,\bm l}=\widehat V_{\bm k-\bm l}$, and
\begin{equation}\label{eq:ae-projected-blocks}
\begin{aligned}
 (B_\perp)_{\bm k,\bm\alpha}
   &=\langle e_{\bm k},V\mathcal P_N^\perp\phi_{\bm\alpha}\rangle,\\
 (H_\perp)_{\bm\beta,\bm\alpha}
   &=\langle\mathcal P_N^\perp\phi_{\bm\beta},
             \mathcal H\mathcal P_N^\perp\phi_{\bm\alpha}\rangle,\\
 (G_\perp)_{\bm\beta,\bm\alpha}
   &=\langle\mathcal P_N^\perp\phi_{\bm\beta},
             \mathcal P_N^\perp\phi_{\bm\alpha}\rangle .
\end{aligned}
\end{equation}
The difficulty in assembling \eqref{eq:ae-projected-blocks} lies in
the infinite Fourier tails. Evaluating the inner product using
$\mathcal P_N^\perp\phi_{\bm\alpha}
=\phi_{\bm\alpha}-\mathcal P_N\phi_{\bm\alpha}$ directly can
cause a loss of significant digits in floating-point arithmetic,
since the two terms become nearly equal as $N$ increases. 
A second Fourier cutoff would have to resolve the algebraic decay
of the tails. To retain the $O(N^d\log N)$ complexity of the FFT,
we avoid this truncation by re-expanding the tails.

\subsection{Re-expansion of the Fourier tails}
\label{sec:ae-reexpansion}
The blocks in \eqref{eq:ae-projected-blocks} involve the Fourier tails
of both $\phi_{\bm\alpha}$ and $V$. We replace the singular parts
of these functions by localized profiles $\phi^\eta_{\bm\alpha}$
and $V^\eta$, respectively, and retain the low frequencies of the
differences. More precisely, we write
\begin{equation}\label{eq:ae-reexpansion}
 \begin{aligned}
 \phi_{\bm\alpha}
 &\simeq \phi^\eta_{\bm\alpha}
        +\mathcal P_N(\phi_{\bm\alpha}-\phi^\eta_{\bm\alpha}),\\
 V&\simeq V^\eta+\mathcal P_N(V-V^\eta).
 \end{aligned}
\end{equation}
We choose $\eta$ so that the profiles reproduce the high-frequency
tails to the desired accuracy and the overlap of profiles at
distinct singular points is negligible in physical space. 

In \eqref{eq:ae-tail-space}, the low-frequency correction to
$\phi^\eta_{\bm\alpha}$ is removed by $\mathcal P_N^\perp$. Hence
\[
 \mathcal P_N^\perp\phi_{\bm\alpha}
 \simeq \phi^\eta_{\bm\alpha}
 -\sum_{|\bm k|_\infty\le N}U_{\bm k,\bm\alpha}e_{\bm k},
 \qquad
 U_{\bm k,\bm\alpha}=\widehat{\phi^\eta}_{\bm\alpha,\bm k}.
\]
For any multiplier $V$, define
\[
 B[V]_{\bm k,\bm\alpha}
   =\langle e_{\bm k},V\phi^\eta_{\bm\alpha}\rangle,\quad
 C[V]_{\bm\beta,\bm\alpha}
   =\langle\phi^\eta_{\bm\beta},V\phi^\eta_{\bm\alpha}\rangle,\quad
 K_{\bm\beta,\bm\alpha}
   =\langle\nabla\phi^\eta_{\bm\beta},\nabla\phi^\eta_{\bm\alpha}\rangle .
\]
Since $\mathcal P_N$ commutes with $-\Delta$, subtracting the
retained modes in \eqref{eq:ae-projected-blocks} gives
\begin{equation}\label{eq:ae-block-local}
 \begin{aligned}
 B_\perp &\simeq B[V]-V_NU,\\
 H_\perp &\simeq K+C[V]-U^*T_NU-U^*B[V]-B[V]^*U+U^*V_NU,\\
 G_\perp &\simeq C[1]-U^*U.
 \end{aligned}
\end{equation}

Next, we illustrate the assembly of \eqref{eq:ae-block-local} for
$V_p=\gamma_p V_{\mathrm{Coulomb}}$ in
Assumption~\ref{ass:point_singularity}.
Near the origin, the singular parts of $\Phi_0$ and
$V_{\mathrm{Coulomb}}$ are $-2\pi^3\rho$ and $-1/\rho$,
respectively, where $\rho=|\bm x|$. Following the Ewald
decomposition~\cite{toukmaji1996ewald}, we use the radial profiles
\begin{equation}\label{eq:ae-screen}
 \Phi_\eta(\rho)=\rho\,\operatorname{erfc}(\eta\rho)
                 -\frac{e^{-\eta^2\rho^2}}{\eta\sqrt\pi},
 \qquad
 G_\eta(\rho)=\frac{\operatorname{erfc}(\eta\rho)}{\rho}.
\end{equation}
Define the periodic profile
\[
 \Phi_0^\eta(\bm x)=-2\pi^3\sum_{\bm n\in\mathbb Z^3}
                     \Phi_\eta(|\bm x+\bm n|).
\]
The Fourier coefficients of the periodizations of $\Phi_\eta$ and
$G_\eta$ are their Fourier transforms on $\mathbb R^3$ evaluated
at integer frequencies. At $\bm k=\bm0$ the values are
$-\pi/(4\eta^4)$ and $\pi/\eta^2$, respectively.
For $\bm k\ne\bm0$, with $z=\pi^2|\bm k|^2/\eta^2$, we have
\begin{equation}\label{eq:ae-screen-transform}
 \widehat{\Phi}_\eta(\bm k)
  =-\frac{1-(1+z)e^{-z}}{2\pi^3|\bm k|^4},
 \qquad
 \widehat G_\eta(\bm k)=\frac{1-e^{-z}}{\pi|\bm k|^2}.
\end{equation}
Thus $\Phi_0^\eta$ matches the $|\bm k|^{-4}$ tail of $\Phi_0$ up to an exponentially small error,
\[
 \widehat{\Phi_0}_{\bm k}-\widehat{\Phi_0^\eta}_{\bm k}
   =\frac{(1+z)e^{-z}}{|\bm k|^4},\qquad \bm k\ne\bm0.
\]
For fixed $\eta>0$, the errors in \eqref{eq:ae-reexpansion}
decay faster than any power of $N$, since $W$ is smooth and
multiplication by $S_{\bm\alpha}$ involves only finitely many
Fourier shifts. We take
\begin{equation}\label{eq:ae-periodization}
 \begin{aligned}
 \phi^\eta_{p,\bm\alpha}(\bm x)
   &=\Phi_0^\eta(\bm x-\bm x_p)S_{\bm\alpha}(\bm x-\bm x_p),\\
 V^\eta(\bm x)
   &=-\sum_p\gamma_p\sum_{\bm n\in\mathbb Z^3}
                       G_\eta(|\bm x-\bm x_p+\bm n|).
 \end{aligned}
\end{equation}
Using Assumption~\ref{ass:point_singularity}, split
$V=V^\eta+W^\eta$ with
\[
 W^\eta(\bm x)=W(\bm x)+\sum_{p=1}^{n_p}V_p(\bm x-\bm x_p)
                         -V^\eta(\bm x).
\]
The long-range contributions from all centers enter $W^\eta$. By
\eqref{eq:ae-model-coulomb} and \eqref{eq:ae-screen-transform},
\begin{equation}\label{eq:ae-smooth-coeff}
 \widehat{W}^{\eta}_{\bm k}=\widehat W_{\bm k}
  +\sum_p\gamma_p e^{-2\pi i\bm k\cdot\bm x_p}
    \begin{cases}
      -e^{-\pi^2|\bm k|^2/\eta^2}/(\pi|\bm k|^2),&\bm k\ne\bm0,\\
      -\pi/2+\pi/\eta^2,&\bm k=\bm0 .
    \end{cases}
\end{equation}

\subsubsection*{Choice of the screening parameter}

Let $r_m>0$ denote the minimum distance between any two distinct
singular points, including their periodic images. For $\eta\geq1$,
\eqref{eq:ae-screen} yields the Gaussian decay estimates
\[
    |\Phi_\eta(\rho)|+\rho|G_\eta(\rho)|
    \lesssim \exp(-\eta^2\rho^2).
\]
To estimate the overlap between two distinct centers $\bm a$
and $\bm b$, we observe that
\[
    |\bm x-\bm a|^2+|\bm x-\bm b|^2
    =2\left|\bm x-\frac{\bm a+\bm b}{2}\right|^2
    +\frac{|\bm a-\bm b|^2}{2}.
\]
Consequently, the product of the two Gaussian factors decays
exponentially with the separation of the centers. 
Summing over all relative lattice translations, we obtain a
total truncation error of order
$O(\exp(-\eta^2r_m^2/2))$ for fixed order.

The choice of $\eta$ also affects the accuracy of the screening
approximation in Fourier space. By \eqref{eq:ae-screen-transform},
the relative errors in the nonzero Fourier coefficients of
$\Phi_0$ and the Coulomb kernel are given by $(1+z)e^{-z}$ and
$e^{-z}$, respectively, where $z=\pi^2|\bm{k}|^2/\eta^2$.
Since multiplication by $S_{\bm{\alpha}}$ shifts each Fourier
index by at most $r-1$, the shifted frequencies have magnitude
at least $N-r+2$ whenever $|\bm{k}|_\infty>N\geq r-1$.

Combining the error estimates in physical and Fourier space,
we choose the screening parameter $\eta$ to satisfy
\begin{equation}\label{eq:ae-eta-rule}
    e^{-r_m^2\eta^2/2}\leq\varepsilon,
    \qquad
    (1+z)e^{-z}\leq\varepsilon,
    \quad z=\frac{\pi^2(N-r+2)^2}{\eta^2},
\end{equation}
for a prescribed tolerance $0<\varepsilon<1$.
The first condition controls the overlap error in physical space,
while the second controls the screening error in Fourier space.
In particular, for fixed $r_m$ and $r$, balancing the two
exponential factors yields $\eta\asymp\sqrt{N}$, ensuring that the assembly error $\varepsilon(N)\lesssim e^{-cN}$ for some $c>0$.

\subsection{Matrix Assembly}
\label{sec:ae-assembly}
For a column associated with $\bm x_p$, we have
\begin{equation}\label{eq:ae-mixed-local}
\begin{aligned}
 U_{\bm k,\bm\alpha}
   &=-2\pi^3e^{-2\pi i\bm k\cdot\bm x_p}
        \widehat{(\Phi_\eta S_{\bm\alpha})}_{\bm k},\\
 B[V^\eta]_{\bm k,\bm\alpha}
   &\simeq 2\pi^3\gamma_p e^{-2\pi i\bm k\cdot\bm x_p}
          \widehat{(G_\eta \Phi_\eta S_{\bm\alpha})}_{\bm k},\\
 B[W^\eta]_{\bm k,\bm\alpha}
   &\simeq\sum_{|\bm k-\bm\nu|_{\infty}\leq  N} e^{-2\pi i\bm \nu \cdot\bm x_p}\widehat{W}^{\eta}_{\bm k-\bm\nu} 
         (\widehat{\Phi_\eta S_{\bm \alpha}})_{\bm\nu}.
\end{aligned}
\end{equation}
For two functions at $\bm x_p$, let $\bm\mu=\bm\alpha+\bm\beta$.
Since $S_{\bm\beta}S_{\bm\alpha}=S_{\bm\mu}$, we have
\begin{equation}\label{eq:ae-small-local}
\begin{aligned}
 C[1]_{\bm\beta,\bm\alpha}
  &\simeq 4\pi^6\widehat{(\Phi_\eta^2S_{\bm\mu})}_{\bm0},\\
 C[V^\eta]_{\bm\beta,\bm\alpha}
  &\simeq -4\pi^6\gamma_p\widehat{(G_\eta \Phi_\eta^2 S_{\bm\mu})}_{\bm0},\\
 C[W^\eta]_{\bm\beta,\bm\alpha}
  &\simeq 4\pi^6\sum_{|\bm\nu|_{\infty}\leq  N}
  e^{-2\pi i\bm\nu\cdot\bm x_p}
  \widehat{W}^\eta_{-\bm\nu}
  \widehat{(\Phi_\eta^2S_{\bm\mu})}_{\bm\nu},\\
 K_{\bm\beta,\bm\alpha}
  &\simeq 4\pi^6\widehat{(-\Phi_\eta\Delta \Phi_\eta\,S_{\bm\mu})}_{\bm0}\\
  &\quad+16\pi^8\sum_{j:\,\alpha_j\beta_j>0}\alpha_j\beta_j
   \left(\widehat{(\Phi_\eta^2S_{\bm\mu-2\bm e_j})}_{\bm0}
        -\widehat{(\Phi_\eta^2S_{\bm\mu})}_{\bm0}\right).
\end{aligned}
\end{equation}
For the last identity, integrate
$\nabla \Phi_\eta\cdot\nabla(\Phi_\eta S_{\bm\mu})$ by parts and use
$\cos^2 t=1-\sin^2 t$ in
$\Phi_\eta^2\nabla S_{\bm\beta}\cdot\nabla S_{\bm\alpha}$.
For $p\ne q$, we neglect the overlap entries of $C[1]$, $C[V]$,
and $K$ when $\eta$ satisfies the separation condition in \eqref{eq:ae-eta-rule}.

\subsubsection*{Tabulation of the Fourier coefficients}

The assembly of the matrices in \eqref{eq:ae-mixed-local}
and \eqref{eq:ae-small-local} requires the Fourier transforms
of five radial functions,
\begin{equation}\label{eq:ae-radial-functions}
    \Phi_\eta,\qquad
    G_\eta\Phi_\eta,\qquad
    \Phi_\eta^2,\qquad
    G_\eta\Phi_\eta^2,\qquad
    -\Phi_\eta\Delta\Phi_\eta,
\end{equation}
and their products with the trigonometric factors $S_{\bm\alpha}$.

By radial symmetry and scaling, each function $g_\eta$ in
\eqref{eq:ae-radial-functions} satisfies
\begin{equation}\label{eq:ae-radial-scaling}
    \widehat{g_\eta}(\bm k)
    =\eta^{-\sigma}F_g(|\bm k|/\eta),
    \qquad
    F_g(\xi):=4\pi\int_0^\infty
    \rho^2g_1(\rho)\operatorname{sinc}(2\pi\xi\rho)\,
    \mathrm d\rho,
\end{equation}
where $\sigma=4,3,5,4,3$, respectively, and
$\operatorname{sinc}(x)=\sin(x)/x$ with
$\operatorname{sinc}(0)=1$.
Moreover, the Gaussian decay of these functions in physical
space ensures that $F_g$ extends to an analytical function~\cite{stein2003complex}.
The Fourier coefficients involving the trigonometric factors
are subsequently computed through the recurrence relation
\begin{equation}\label{eq:ae-sine-shift}
    \widehat{(g_\eta S_{\bm\alpha+\bm e_j})}_{\bm k}
    =
    \frac{
        \widehat{(g_\eta S_{\bm\alpha})}_{\bm k-\bm e_j}
        -
        \widehat{(g_\eta S_{\bm\alpha})}_{\bm k+\bm e_j}
    }{2\mathrm i},
\end{equation}
where $\bm e_j$ denotes the $j$-th Cartesian unit vector.
Starting from $S_{\bm0}=1$, we apply \eqref{eq:ae-sine-shift}
recursively in increasing order of $|\bm\alpha|$.

In practice, only the Fourier transforms of $G_\eta\Phi_\eta$
and $\Phi_\eta^2$ require tabulation. Accounting for the
frequency shifts in \eqref{eq:ae-sine-shift}, it suffices to
consider $\xi\in[0,\sqrt{3}(N+r)/\eta]$ for $N\geq r-1$.
Exploiting the analyticity of $F_g$, we precompute its values
at Chebyshev nodes by numerical quadrature and employ piecewise
polynomial interpolation to evaluate the required Fourier
coefficients. The resulting interpolation tables are independent
of $\eta$ and can be reused for all singular centers.
The Fourier transform of $\Phi_\eta$ is explicitly available
from \eqref{eq:ae-screen-transform}, while those of
$G_\eta\Phi_\eta^2$ and $-\Phi_\eta\Delta\Phi_\eta$ are
required only in \eqref{eq:ae-small-local}. Since the latter
involve at most
$\#\{\bm\mu\in\mathbb N^3:|\bm\mu|\leq 2r-2\}
=\binom{2r+1}{3}$ frequency samples per profile, independently
of $N$, we evaluate them directly by numerical quadrature.

\subsubsection*{Computational cost}
Let $m=\dim\mathscr A_r$.
For fixed $r$ and interpolation accuracy, constructing the
interpolation tables for $G_\eta\Phi_\eta$ and $\Phi_\eta^2$
requires $O(1+N/\eta)$ direct evaluations of
\eqref{eq:ae-radial-scaling}, while the remaining two products
require only $O(1)$ evaluations. Since there are $O(N^2)$
distinct values of $|\bm k|^2$, the total tabulation cost is
$O\bigl(N_{\mathrm{quad}}(1+N/\eta)+N^2\bigr)$,
where $N_{\mathrm{quad}}$ denotes the maximum number of
quadrature nodes per evaluation. For $N_{\mathrm{quad}}=O(N)$
and $\eta\geq1$, this cost is negligible
compared with the $O(N^3\log N)$ cost of a three-dimensional FFT.

We store $V_N$ through its $(4N+1)^d$ Fourier coefficients
and retain the matrix products in \eqref{eq:ae-block-local}
in factored form, requiring $O(mN^d+m^2)$ additional storage.
Each matrix--vector product in \eqref{eq:ae-block-projected}
involves a single convolution, $V_N(\bm c-U\bm b)$, evaluated
using a zero-padded FFT. In summary, the computational
cost per iteration is therefore   $O(N^d\log N+mN^d+m^2)$.

\section{Numerical Experiments}
\label{sec:numerical}
Let $(\lambda_n^N,\psi_n^N)$ denote the $n$-th AREFSM eigenpair.
We write $\lambda_n^{\mathrm{ref}}$ for the corresponding reference
eigenvalue and $E_n^{\mathrm{ref}}$ for the span of the associated
reference eigenfunctions. We measure the absolute eigenvalue error
and the relative $H^1$ errors in the projected and full eigenfunctions
by
\begin{align}
    \mathrm{EigErr}_n
    &:= |\lambda_n^N-\lambda_n^{\mathrm{ref}}|,
    \label{eq:aefsm-EigErr}\\
    \mathrm{pH1Err}_n
    &:= \min_{\psi\in E_n^{\mathrm{ref}}}
    \frac{\|\mathcal{P}_N(\psi_n^N-\psi)\|_{H^1}}
         {\|\mathcal{P}_N\psi_n^N\|_{H^1}},
    \label{eq:aefsm-pH1Err}\\
    \mathrm{H1Err}_n
    &:= \min_{\psi\in E_n^{\mathrm{ref}}}
    \frac{\|\psi_n^N-\psi\|_{H^1}}{\|\psi_n^N\|_{H^1}}.
    \label{eq:aefsm-H1Err}
\end{align}
For a multiple eigenvalue, the minimization makes both eigenfunction
errors independent of the choice of reference basis.

Throughout this section, we average each error indicator over the
first eight eigenstates, counting multiplicities. Thus,
\[
    Q:=\frac{1}{8}\sum_{n=1}^{8}Q_n,
    \qquad
    Q\in\{\mathrm{EigErr},\mathrm{pH1Err},\mathrm{H1Err}\}.
\]
The theoretical convergence orders for $\mathrm{EigErr}$,
$\mathrm{pH1Err}$, and $\mathrm{H1Err}$ are $2(s+1+r)$,
$s+1+r+b$, and $s+1+r$, respectively. We estimate each order $p$
from a least-squares fit of $\log Q=c-p\log N$ over the cutoffs
listed in the corresponding table caption.

\par
\ifdim\dimexpr\pagegoal-\pagetotal\relax<10\baselineskip\newpage\fi
\begingroup
\setlength{\intextsep}{7pt plus 2pt minus 2pt}
\subsection{Single point singularity cases}
\label{subsec:aefsm-benchmark}

We first examine how the order $r$ affects the convergence
of AREFSM for a one-dimensional Dirac delta potential and a
three-dimensional periodic Coulomb potential. In both tests, $r=0$
corresponds to the standard FSM.

\subsubsection*{One-dimensional Dirac delta potential}
\label{subsubsec:aefsm-delta}

For $V(x)=-8\pi\delta(x)$, $s=(-0.5)^{\m}$ and $b=0.5^{\m}$.
We use the analytical eigenpairs as the reference. By symmetry, only
$\Phi_0 S_0,\Phi_0 S_2,\ldots,\Phi_0 S_{r-2}$ are needed for the
even states when $r$ is even. Table~\ref{tab:aefsm-1d} counts
these active functions.

Table~\ref{tab:aefsm-1d} and Figure~\ref{fig:aefsm-1d} show that
the observed orders of $\mathrm{EigErr}$ and $\mathrm{H1Err}$
agree with the predicted orders $(2r+1)^{\m}$ and $(r+0.5)^{\m}$,
respectively. For $r=2,4,6$, the projected error $\mathrm{pH1Err}$
converges faster than the guaranteed order $(r+1)^{\m}$.
Its fitted order is close to $2r+1$ and nearly coincides with
that of $\mathrm{EigErr}$. At $r=6$, both fitted orders are $12.94$.
This agreement is observed in the symmetric test.

\begin{table}[!htbp]
    \centering
    \caption{Theoretical and observed convergence orders for the 1D potential
    $V(x)=-8\pi\delta(x)$. The basis size counts the even AR
    functions. We fit the mean errors over the first eight states at
    $N=64,128,256$ using the analytical eigenpairs as the reference.}
    \label{tab:aefsm-1d}
    \small
    \setlength{\tabcolsep}{3pt}
    \renewcommand{\arraystretch}{1.10}
    \begin{tabular*}{\linewidth}{@{\extracolsep{\fill}}cc*{6}{c}@{}}
        \toprule
        \multicolumn{2}{c}{Parameters} & \multicolumn{3}{c}{Theoretical orders}
        & \multicolumn{3}{c}{Observed orders}\\
        \cmidrule(lr){1-2}\cmidrule(lr){3-5}\cmidrule(lr){6-8}
        $r$ & Basis size & EigErr & pH1Err & H1Err
        & EigErr & pH1Err & H1Err\\
        \midrule
        $0$ & $0$ & $1.0^\m$ & $1.0^\m$ & $0.5^\m$ & $0.98$ & $0.99$ & $0.50$ \\
        $2$ & $1$ & $5.0^\m$ & $3.0^\m$ & $2.5^\m$ & $4.98$ & $4.98$ & $2.49$ \\
        $4$ & $2$ & $9.0^\m$ & $5.0^\m$ & $4.5^\m$ & $8.96$ & $8.96$ & $4.48$ \\
        $6$ & $3$ & $13.0^\m$ & $7.0^\m$ & $6.5^\m$ & $12.94$ & $12.94$ & $6.47$ \\
        \bottomrule
    \end{tabular*}
\end{table}

\begin{figure}[!htbp]
    \centering
    \includegraphics[width=0.95\linewidth]{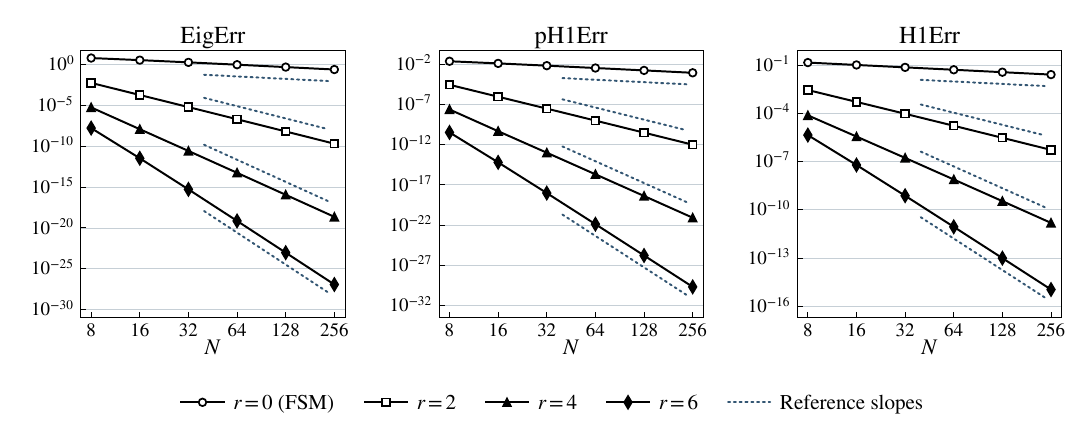}
    \caption{Mean errors versus the cutoff $N$ for $V(x)=-8\pi\delta(x)$.
    The panels show the eigenvalue error and the projected and full
    $H^1$ errors, from left to right. The dotted lines indicate orders
    $2r+1$, $2r+1$, and $r+0.5$. The middle panel uses the rate
    observed in this symmetric test.}
    \label{fig:aefsm-1d}
\end{figure}

\ifdefined\AESectionPreview\clearpage\fi
\subsubsection*{Three-dimensional Coulomb potential}
\label{subsubsec:aefsm-coulomb}

For the periodic Coulomb test, we set $V=16\pi V_{\mathrm{Coulomb}}$
with $V_{\mathrm{Coulomb}}$ as in \eqref{eq:ae-model-coulomb}.
Here $s=0.5^{\m}$ and $b=1^{\m}$. We compute the reference
eigenpairs using AREFSM with $r_{\mathrm{ref}}=6$ and
$N_{\mathrm{ref}}=96$.

Table~\ref{tab:aefsm-3d} and Figure~\ref{fig:aefsm-3d} show that
the projected $H^1$ error converges approximately one order faster
than the full $H^1$ error, as predicted by the theory. The difference
between the two fitted orders ranges from $0.95$ to $1.06$.
The observed eigenvalue convergence orders are close to $2r+3$
for $r=0,1,2$.

\begin{table}[!htbp]
    \centering
    \caption{Theoretical and observed convergence orders for the 3D periodic
    potential $V=16\pi V_{\mathrm{Coulomb}}$. We fit the mean errors
    over the first eight states at $N=24,28,\ldots,48$. The AREFSM
    reference uses $r_{\mathrm{ref}}=6$ and $N_{\mathrm{ref}}=96$.}
    \label{tab:aefsm-3d}
    \small
    \setlength{\tabcolsep}{3pt}
    \renewcommand{\arraystretch}{1.10}
    \begin{tabular*}{\linewidth}{@{\extracolsep{\fill}}cc*{6}{c}@{}}
        \toprule
        \multicolumn{2}{c}{Parameters} & \multicolumn{3}{c}{Theoretical orders}
        & \multicolumn{3}{c}{Observed orders}\\
        \cmidrule(lr){1-2}\cmidrule(lr){3-5}\cmidrule(lr){6-8}
        $r$ & Basis size & EigErr & pH1Err & H1Err
        & EigErr & pH1Err & H1Err\\
        \midrule
        $0$ & $0$ & $3.0^\m$ & $2.5^\m$ & $1.5^\m$ & $2.80$ & $2.53$ & $1.52$ \\
        $1$ & $1$ & $5.0^\m$ & $3.5^\m$ & $2.5^\m$ & $4.95$ & $3.61$ & $2.55$ \\
        $2$ & $4$ & $7.0^\m$ & $4.5^\m$ & $3.5^\m$ & $6.79$ & $4.39$ & $3.44$ \\
        $3$ & $10$ & $9.0^\m$ & $5.5^\m$ & $4.5^\m$ & $9.88$ & $5.69$ & $4.74$ \\
        \bottomrule
    \end{tabular*}
\end{table}

\begin{figure}[!htbp]
    \centering
    \includegraphics[width=0.95\linewidth]{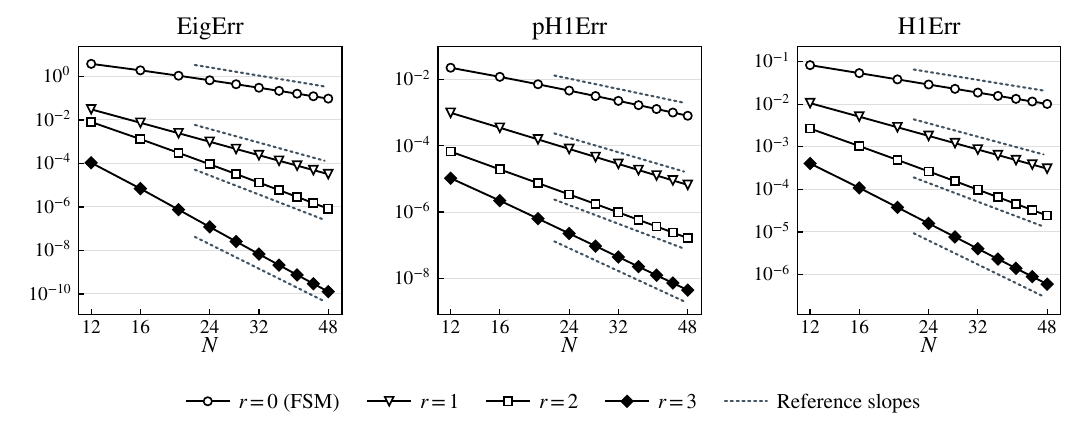}
    \caption{Mean errors versus $N$ for a single Coulomb center in 3D.
    The curves compare the FSM ($r=0$) with AREFSM ($r=1,2,3$).
    The dotted lines show the orders $2r+3$, $r+2.5$, and $r+1.5$
    for the eigenvalue, projected $H^1$, and full $H^1$ errors, respectively.}
    \label{fig:aefsm-3d}
\end{figure}

\subsubsection*{Accuracy at a fixed Fourier cutoff}

Table~\ref{tab:aefsm-means} compares the two test problems at
$N=32$. For the Dirac delta potential, adding three even functions ($r=6$)
reduces $\mathrm{EigErr}$ and $\mathrm{pH1Err}$ by factors of
$3.7\times10^{15}$ and $6.8\times10^{15}$, respectively. The full
$H^1$ error decreases from $7.17\times10^{-2}$ to $7.53\times10^{-10}$.
For the Coulomb potential, adding ten basis functions ($r=3$)
reduces $\mathrm{EigErr}$, $\mathrm{pH1Err}$, and $\mathrm{H1Err}$
by factors of approximately $4.4\times10^7$, $5.2\times10^4$,
and $4.6\times10^3$, respectively.

\begin{table}[!htbp]
    \centering
    \caption{Mean errors for the first eight states at $N=32$.
    The last three columns give the absolute eigenvalue error and
    the relative projected and full $H^1$ errors. The basis size
    counts functions added to the FSM ($r=0$), with only even
    AR functions for the Dirac delta potential.}
    \label{tab:aefsm-means}
    \small
    \setlength{\tabcolsep}{3pt}
    \renewcommand{\arraystretch}{1.10}
    \begin{tabular*}{\linewidth}{@{\extracolsep{\fill}}lccrrr@{}}
        \toprule
        Model problem & $r$ & Basis size & EigErr & pH1Err & H1Err \\
        \midrule
        1D Dirac delta & $0$ & $0$ & $1.96\times 10^{0}$ & $6.48\times 10^{-3}$ & $7.17\times 10^{-2}$ \\
        & $2$ & $1$ & $6.45\times 10^{-6}$ & $2.97\times 10^{-8}$ & $9.32\times 10^{-5}$ \\
        & $4$ & $2$ & $2.71\times 10^{-11}$ & $9.89\times 10^{-14}$ & $1.69\times 10^{-7}$ \\
        & $6$ & $3$ & $5.26\times 10^{-16}$ & $9.54\times 10^{-19}$ & $7.53\times 10^{-10}$ \\
        \midrule
        3D Coulomb & $0$ & $0$ & $3.01\times 10^{-1}$ & $2.29\times 10^{-3}$ & $1.87\times 10^{-2}$ \\
        & $1$ & $1$ & $2.39\times 10^{-4}$ & $2.85\times 10^{-5}$ & $8.61\times 10^{-4}$ \\
        & $2$ & $4$ & $1.32\times 10^{-5}$ & $9.77\times 10^{-7}$ & $9.84\times 10^{-5}$ \\
        & $3$ & $10$ & $6.80\times 10^{-9}$ & $4.39\times 10^{-8}$ & $4.05\times 10^{-6}$ \\
        \bottomrule
    \end{tabular*}
\end{table}
\subsection{Multiple point singularities cases}
\label{subsec:aefsm-multiple}
We translate the AR functions as in
\eqref{eq:ae-model-trial} for multiple singularities. We retain the same error measures and
average over the first eight eigenstates in both tests.
\subsubsection*{Six Dirac delta interactions in one dimension}
On the periodic unit interval we take
$V(x)=\sin(2\pi x)+\sum_{p=1}^{6}\gamma_p\,\delta(x-x_p)$ with
\[
    \begin{aligned}
        (x_p)_{p=1}^{6}
        &=(0.08,\,0.21,\,0.39,\,0.57,\,0.74,\,0.91),\\
        (\gamma_p)_{p=1}^{6}
        &=(-12,\,7,\,-9,\,6,\,-7,\,9).
    \end{aligned}
\]
For $r=2,4$ we use $6$ and $18$ AR functions, respectively.
At $r=4$ the local indices are $0,2,3$. The six-site potential
has no reflection symmetry, so the odd function $\Phi_0S_3$
is included at every site.

We compute the periodic reference solution by solving the equation
between successive sites and imposing continuity of $\psi$ and the
jump condition $\psi'(x_p^+)-\psi'(x_p^-)=\gamma_p\psi(x_p)$ at each site.

\begin{table}[!htbp]
    \centering
    \caption{Mean errors over the first eight states for six Dirac delta
    interactions with the smooth background $\sin(2\pi x)$.
    The columns for $r=0,2,4$ use $0$, $6$, and $18$ AR
    functions, respectively. The last row gives the orders fitted at
    $N=64,128,256$.}
    \label{tab:multi-delta}
    \footnotesize
    \setlength{\tabcolsep}{2.25pt}
    \renewcommand{\arraystretch}{1.12}
    \medmuskip=1.3mu
    \resizebox{\linewidth}{!}{%
    \begin{tabular}{@{}c*{9}{c}@{}}
        \toprule
        & \multicolumn{3}{c}{EigErr} & \multicolumn{3}{c}{pH1Err}
        & \multicolumn{3}{c}{H1Err}\\
        \cmidrule(lr){2-4}\cmidrule(lr){5-7}\cmidrule(lr){8-10}
        $N$ & $r=0$ & $r=2$ & $r=4$
            & $r=0$ & $r=2$ & $r=4$
            & $r=0$ & $r=2$ & $r=4$\\
        \midrule
        $8$ & $2.86\times10^{0}$ & $2.02\times10^{-3}$ & $3.47\times10^{-7}$ & $4.91\times10^{-2}$ & $3.29\times10^{-5}$ & $3.40\times10^{-9}$ & $1.80\times10^{-1}$ & $1.81\times10^{-3}$ & $1.50\times10^{-5}$ \\
        $12$ & $1.93\times10^{0}$ & $3.13\times10^{-4}$ & $2.38\times10^{-8}$ & $3.12\times10^{-2}$ & $5.19\times10^{-6}$ & $2.34\times10^{-10}$ & $1.43\times10^{-1}$ & $6.74\times10^{-4}$ & $3.68\times10^{-6}$ \\
        $16$ & $1.50\times10^{0}$ & $8.12\times10^{-5}$ & $1.44\times10^{-9}$ & $2.58\times10^{-2}$ & $1.47\times10^{-6}$ & $1.33\times10^{-11}$ & $1.23\times10^{-1}$ & $3.72\times10^{-4}$ & $1.13\times10^{-6}$ \\
        $32$ & $7.63\times10^{-1}$ & $2.61\times10^{-6}$ & $5.80\times10^{-12}$ & $1.26\times10^{-2}$ & $4.06\times10^{-8}$ & $2.31\times10^{-13}$ & $8.60\times10^{-2}$ & $6.55\times10^{-5}$ & $6.54\times10^{-8}$ \\
        $64$ & $3.86\times10^{-1}$ & $8.53\times10^{-8}$ & $1.33\times10^{-14}$ & $6.16\times10^{-3}$ & $1.31\times10^{-9}$ & $2.82\times10^{-15}$ & $6.03\times10^{-2}$ & $1.18\times10^{-5}$ & $3.14\times10^{-9}$ \\
        $128$ & $1.94\times10^{-1}$ & $2.77\times10^{-9}$ & $2.88\times10^{-17}$ & $3.07\times10^{-3}$ & $4.50\times10^{-11}$ & $2.82\times10^{-17}$ & $4.25\times10^{-2}$ & $2.11\times10^{-6}$ & $1.44\times10^{-10}$ \\
        $256$ & $9.72\times10^{-2}$ & $8.44\times10^{-11}$ & $5.53\times10^{-20}$ & $1.53\times10^{-3}$ & $1.33\times10^{-12}$ & $1.12\times10^{-19}$ & $3.00\times10^{-2}$ & $3.71\times10^{-7}$ & $6.36\times10^{-12}$ \\
        \midrule
        Order & $0.99$ & $4.99$ & $8.94$ & $1.00$ & $4.97$ & $7.31$ & $0.50$ & $2.50$ & $4.47$ \\
        \bottomrule
    \end{tabular}}
\end{table}

\begin{figure}[!htbp]
    \centering
    \includegraphics[width=0.98\linewidth]{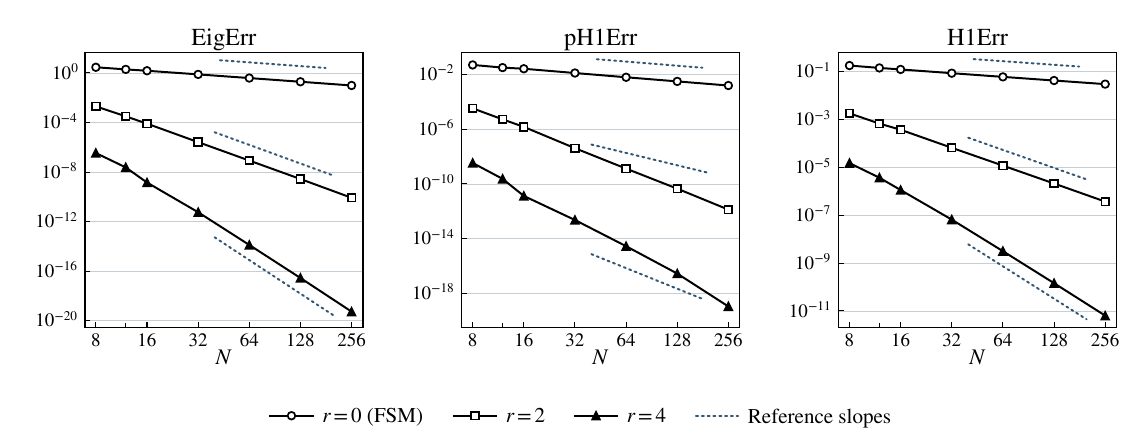}
    \caption{Mean errors versus $N$ for six Dirac delta interactions.
    The dotted lines indicate orders $2r+1$, $r+1$, and $r+0.5$ for
    the eigenvalue, projected $H^1$, and full $H^1$ errors, respectively.
    At $r=4$, the fitted order of the projected error is $7.31$
    (Table~\ref{tab:multi-delta}), above the reference order $5$.}
    \label{fig:multi-delta}
\end{figure}

Table~\ref{tab:multi-delta} and Figure~\ref{fig:multi-delta} show
that the orders of $\mathrm{EigErr}$ are $0.99$, $4.99$, and $8.94$,
approximately twice those of $\mathrm{H1Err}$. At $r=4$ the projected
error has fitted order $7.31$, between the single-site prediction
$5^{\m}$ and the observed eigenvalue order. The projected and
eigenvalue orders observed in the symmetric test need not coincide
for several sites.

\ifdefined\AEInsertPage\AEInsertPage{Numerical experiments. Four FCC Coulomb sites}\fi
\subsubsection*{Four Coulomb singularities on a face-centered cubic lattice}
We consider the periodic potential
\[
    V(\bm x)=\pi\sum_{p=1}^{4}V_{\mathrm{Coulomb}}(\bm x-\bm x_p).
\]
The four sites in the face-centered cubic (FCC) cell are
\[
    \begin{aligned}
        \bm x_1&=(0,0,0), &\qquad
        \bm x_2&=(0,\tfrac12,\tfrac12),\\
        \bm x_3&=(\tfrac12,0,\tfrac12), &
        \bm x_4&=(\tfrac12,\tfrac12,0).
    \end{aligned}
\]

The choices $r=1,2$ in \eqref{eq:ae-model-sine} add $4$ and $16$
basis functions, respectively. The reference eigenpairs use
$r_{\mathrm{ref}}=4$ and $N_{\mathrm{ref}}=96$.
For the reported $\eta=12$ and separation $r_m=1/\sqrt2$,
the overlap factor is $e^{-36}\approx2.32\times10^{-16}$.
For $r=2$ the Fourier factor in \eqref{eq:ae-eta-rule} is
$0.70$, $6.70\times10^{-2}$, and $4.45\times10^{-7}$ at
$N=4,8,16$, respectively. It is below $2.36\times10^{-29}$ for
$N\geq32$. Thus, the re-expansion method can affect the coarsest rows, and we use only $N=32,48,64$ to estimate convergence orders.

\begin{table}[!htbp]
    \centering
    \caption{Mean errors over the first eight states for four Coulomb sites
    in a face-centered cubic (FCC) cell. The reference uses
    $r_{\mathrm{ref}}=4$ and $N_{\mathrm{ref}}=96$. To limit the
    effect of screening at small cutoffs, we fit the orders in the
    last row using $N=32,48,64$.}
    \label{tab:multi-coulomb}
    \footnotesize
    \setlength{\tabcolsep}{2.25pt}
    \renewcommand{\arraystretch}{1.12}
    \medmuskip=1.3mu
    \resizebox{\linewidth}{!}{%
    \begin{tabular}{@{}c*{9}{c}@{}}
        \toprule
        & \multicolumn{3}{c}{EigErr} & \multicolumn{3}{c}{pH1Err}
        & \multicolumn{3}{c}{H1Err}\\
        \cmidrule(lr){2-4}\cmidrule(lr){5-7}\cmidrule(lr){8-10}
        $N$ & $r=0$ & $r=1$ & $r=2$
            & $r=0$ & $r=1$ & $r=2$
            & $r=0$ & $r=1$ & $r=2$\\
        \midrule
        $4$ & $1.45\times10^{-3}$ & $1.17\times10^{-4}$ & $7.43\times10^{-5}$ & $2.75\times10^{-4}$ & $2.27\times10^{-5}$ & $1.53\times10^{-5}$ & $8.80\times10^{-3}$ & $2.42\times10^{-3}$ & $2.02\times10^{-3}$ \\
        $8$ & $2.02\times10^{-4}$ & $2.15\times10^{-6}$ & $7.93\times10^{-8}$ & $5.75\times10^{-5}$ & $1.12\times10^{-6}$ & $1.39\times10^{-7}$ & $3.23\times10^{-3}$ & $1.79\times10^{-4}$ & $4.41\times10^{-5}$ \\
        $16$ & $2.70\times10^{-5}$ & $7.45\times10^{-8}$ & $6.08\times10^{-10}$ & $1.12\times10^{-5}$ & $1.04\times10^{-7}$ & $5.81\times10^{-9}$ & $1.16\times10^{-3}$ & $2.88\times10^{-5}$ & $2.75\times10^{-6}$ \\
        $32$ & $3.50\times10^{-6}$ & $2.48\times10^{-9}$ & $5.27\times10^{-12}$ & $2.11\times10^{-6}$ & $9.52\times10^{-9}$ & $2.78\times10^{-10}$ & $4.16\times10^{-4}$ & $5.04\times10^{-6}$ & $2.54\times10^{-7}$ \\
        $48$ & $1.05\times10^{-6}$ & $3.35\times10^{-10}$ & $3.20\times10^{-13}$ & $7.82\times10^{-7}$ & $2.33\times10^{-9}$ & $4.59\times10^{-11}$ & $2.27\times10^{-4}$ & $1.82\times10^{-6}$ & $6.22\times10^{-8}$ \\
        $64$ & $4.47\times10^{-7}$ & $8.04\times10^{-11}$ & $4.34\times10^{-14}$ & $3.86\times10^{-7}$ & $8.56\times10^{-10}$ & $1.27\times10^{-11}$ & $1.48\times10^{-4}$ & $8.85\times10^{-7}$ & $2.29\times10^{-8}$ \\
        \midrule
        Order & $2.97$ & $4.95$ & $6.92$ & $2.45$ & $3.48$ & $4.45$ & $1.49$ & $2.51$ & $3.47$ \\
        \bottomrule
    \end{tabular}}
\end{table}

\begin{figure}[!htbp]
    \centering
    \includegraphics[width=0.98\linewidth]{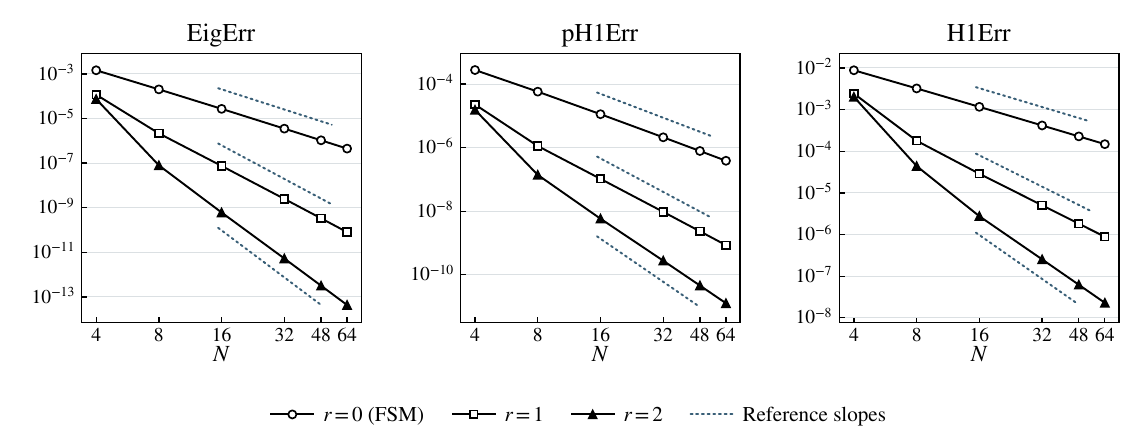}
    \caption{Mean errors versus $N$ for the four FCC sites with screening
    parameter $\eta=12$. The cases $r=0,1,2$ use $0$, $4$, and $16$
   AR functions, respectively. The dotted lines indicate
    orders $2r+3$ for eigenvalues, $r+2.5$ for projected eigenfunctions,
    and $r+1.5$ for full eigenfunctions.}
    \label{fig:multi-coulomb}
\end{figure}

Table~\ref{tab:multi-coulomb} and Figure~\ref{fig:multi-coulomb} show
that $\mathrm{EigErr}$ converges with orders $2.97$, $4.95$ and $6.92$
for $r=0,1,2$. The orders of $\mathrm{pH1Err}$ are $2.45$, $3.48$
and $4.45$. In each case projection improves the observed order by
about one compared with $\mathrm{H1Err}$.

\section{Theoretical Framework}
\label{sec:theoretic}
In this section, we develop a theoretical framework for the AR space and the convergence analysis of AREFSM. The main theoretical results are presented in this section, with their detailed proofs deferred to the appendices. The underlying idea is to characterize the regularity of
eigenfunctions with respect to the Schr\"odinger operator, rather than the Laplace operator associated with Sobolev regularity. Then we identify the singular components responsible for the discrepancy between these two notions of regularity.

For simplicity, we restrict our analysis throughout this section to
a single point singularity, located at the origin without
loss of generality. Specifically, we assume that
\begin{equation}
\label{asp:single_psh}
    V\in PSH^{s,r}, \qquad  s>\max\{d/2-2,-1\},\qquad r\in \mathbb{N}.
\end{equation}
 The analysis extends to multiple isolated
point singularities without essential difficulty.

\subsection{Operator-induced regularity spaces}

Let $M>0$ be sufficiently large so that the shifted
Schr\"odinger operator $\mathcal{H}+M$ is strictly positive.

\begin{definition} For $r\ge -1$, define by spectral calculus the regularity space
\begin{equation}
    \|\psi\|_{\mathscr{O}_r}
    :=
    \left\|
        (\mathcal{H}+M)^{\frac{s+2+r}{2}}\psi
    \right\|_{L^2},\quad 
    \mathscr{O}_r:=\left\{\psi \in L^2:\|\psi\|_{\mathscr{O}_r}<+\infty\right\}.
\end{equation}
\end{definition}

In contrast to classical Sobolev spaces, the operator-induced
regularity spaces incorporate the singular structure of the potential
through the Schr\"odinger operator itself. In particular, for any
eigenpair $(\lambda_n,\psi_n)$ of $\mathcal{H}$, we have
\begin{equation}
    \|\psi_n\|_{\mathscr{O}_r}
    =
    (\lambda_n+M)^{\frac{s+2+r}{2}}
    \|\psi_n\|_{L^2}.
\end{equation}
Consequently, every eigenfunction belongs to $\mathscr{O}_r$ for
arbitrarily large $r$, despite its potentially limited Sobolev
regularity.

The following lemma establishes the relationship between the
operator-induced regularity scale and the classical Sobolev scale
at the baseline regularity.

\begin{lemma}
\label{lem:operator_regularity}
Let $V\in H^s$ with $s>\max\{d/2-2,-1\}$. Then
\begin{equation}
    \mathscr{O}_{-1}=H^{s+1},\qquad \mathscr{O}_0=H^{s+2},
    \qquad
    (\mathcal{H}+M)\mathscr{O}_{r}=\mathscr{O}_{r-2},
    \quad r\geq 1,
\end{equation}
where the first two identities hold with equivalent norms.
\end{lemma}
The proof of Lemma~\ref{lem:operator_regularity} is detailed in Appendix~\ref{app:ae-operator}.
\begin{remark}[Sobolev regularity of the Schr\"odinger equation]
Since every eigenfunction of $\mathcal{H}$ belongs to
$\mathscr{O}_r$ for all $r\in\mathbb{N}$,
Lemma~\ref{lem:operator_regularity} immediately yields its
$H^{s+2}$ regularity. Moreover, the conservation of the
$\mathscr{O}_0$-norm under the Schr\"odinger evolution implies
the preservation of $H^{s+2}$ regularity for the time-dependent
Schr\"odinger equation. This framework can also be extended to
the nonlinear Schr\"odinger equation (NLSE) through suitable
estimates of the nonlinear term in Duhamel's formula,
providing a unified perspective on the results established
in \cite{Mauser2024,bai2025-1d,bai2025-3d}.
\end{remark}

While the baseline regularity space $\mathscr{O}_0$ coincides with
$H^{s+2}$, the higher-order operator-induced regularity spaces
generally differ from their Sobolev counterparts. Nevertheless,
for potentials with point singularities, this discrepancy can be
characterized by a finite-dimensional AR space.

\subsection{AR spaces and admissibility}
The following theorem establishes a decomposition of
$\mathscr{O}_r$ into a finite-dimensional AR space $\widetilde{\mathscr{A}}_r$
and a regular remainder space.
\begin{theorem}
\label{thm:asymptotic_decomposition}
Suppose that $V\in H^s$ satisfies \eqref{asp:single_psh}. Then  there exists a
finite-dimensional space
$\widetilde{\mathscr{A}}_r\subseteq\mathscr{O}_r$ such that
\begin{equation}
    \mathscr{O}_r
    =
    \widetilde{\mathscr{A}}_r\oplus\mathscr{Z}_r,\qquad     \dim\widetilde{\mathscr{A}}_r
    =
    \binom{r+d-1}{d},
\end{equation}
where the regular remainder space $\mathscr{Z}_r\subseteq H^{s+2+r}$ is defined by
\begin{equation}
    \mathscr{Z}_r
    :=
    \left\{
        \psi\in H^{s+2+r}:
        \partial^{\bm{\alpha}}\psi(\bm{0})=0,
        \quad \forall\,|\bm{\alpha}|<r 
    \right\}.
\end{equation}
\end{theorem}
The proof of Theorem~\ref{thm:asymptotic_decomposition} is detailed in Appendix~\ref{app:ae-decomposition}.

\begin{remark}[Asymptotic recovery from Fourier coefficients of arbitrary order]
Theorem~\ref{thm:asymptotic_decomposition} suggests a natural
construction of the AR operator
$\mathcal{A}_{r,N}:\mathscr{X}_N\to H^1$ of arbitrary order
$r\in\mathbb{N}$. For any $\phi\in\mathscr{X}_N$, we define
\begin{equation}
    \mathcal{A}_{r,N}\phi
    :=\phi+\mathcal{P}_N^\perp w,
\end{equation}
where $w\in\widetilde{\mathscr{A}}_r$ is determined by the
matching conditions
\begin{equation}
    \partial^{\bm{\alpha}}
    \bigl(\phi-\mathcal{P}_N w\bigr)(\bm{0})=0,
    \qquad |\bm{\alpha}|<r.
\end{equation}
The recovery operator preserves the low-frequency Fourier
coefficients while reconstructing the high-frequency components
consistent with the asymptotic decomposition.
This construction extends the AR procedure
developed in \cite{li2026asymptoticrecoveryfourierspectral}
for $r\leq 2$ to arbitrary orders $r\in\mathbb{N}$.
\end{remark}

However, Theorem~\ref{thm:asymptotic_decomposition} establishes
the existence of $\widetilde{\mathscr{A}}_r$ without providing
an explicit construction. From the perspective of numerical approximation, the exact
direct-sum decomposition of $\mathscr{O}_r$ is not necessary
for constructing the approximation space. Instead,
it suffices to capture the singular components of
$\mathscr{O}_r$ modulo $H^{s+2+r}$. We therefore introduce the following definition and lemma.

\begin{definition}
\label{def:admissible_asymptotic_space}
A finite-dimensional space
$\mathscr{A}_r\subseteq H^{s+2}$ is said to be an admissible
AR space of order $r$ if
\begin{equation}
    \mathscr{O}_r
    \subseteq
    \mathscr{A}_r+H^{s+2+r}.
\end{equation}
\end{definition}
\begin{lemma}
\label{thm:admissibility}
Let $\mathscr{A}_r\subseteq H^{s+2}$ be a finite-dimensional
space. If
\begin{equation}
\label{eq:admissibl}
    \mathscr{A}_r
    +
    V\bigl(\mathscr{A}_r+C^\infty\bigr)
    \subseteq
    (\mathcal{T}+M)\mathscr{A}_r+H^{s+r},
\end{equation}
then $\mathscr{A}_r$ is an admissible AR space of order $r$.
\end{lemma}
The proof of Lemma~\ref{thm:admissibility} is detailed in Appendix~\ref{app:ae-admissibility}.
\begin{remark}[Optimal dimension of AR space]
Any admissible AR space $\mathscr{A}_r$ satisfies
$\widetilde{\mathscr{A}}_r\subseteq\mathscr{A}_r+H^{s+2+r}$.
Consequently, the minimum dimension is given by
\[
    n_r-\dim\bigl(\widetilde{\mathscr{A}}_r
    \cap H^{s+2+r}\bigr),\qquad \text{where }n_r = \binom{r-1+d}{d}.
\]
In particular, $n_r$ is the optimal whenever
$\widetilde{\mathscr{A}}_r\cap H^{s+2+r}=\{0\}$.
\end{remark}

\subsection{Convergence of AREFSM}

Let $\mathscr{A}_r$ be an admissible AR space of
order $r$, and define the AR-enriched space $\mathscr{Y}_{N,r}=\mathscr{X}_N+\mathscr{A}_r.$
The admissibility of $\mathscr{A}_r$ immediately yields the following approximation results, whose proofs are detailed in Appendices~\ref{app:ae-approximation} and~\ref{app:ae-convergence}. 

\begin{lemma}
\label{lem:enriched_approximation}
Let $\mathscr{A}_r$ be an admissible AR space of
order $r$. Then,
\begin{equation}
    \inf_{\varphi_N\in\mathscr{Y}_{N,r}}
    \|\psi-\varphi_N\|_{H^1}
    \lesssim
    N^{-(s+1+r)}
    \|\psi\|_{\mathscr{O}_r},\quad \forall\,\psi \in \mathscr{O}_r.
\end{equation}
\end{lemma}

\begin{theorem}
\label{thm:AREFSM_convergence}
Suppose that $V\in H^s$ satisfies \eqref{asp:single_psh}, and let $\mathscr{A}_r$
be an admissible AR space of order $r\in\mathbb{N}$.
Let $(\lambda_n^N,\psi_n^N)$ be the $n$-th Galerkin eigenpair
associated with $\mathscr{Y}_{N,r}$ with $\|\psi_n^N\|_{L^2}=1$.
Then, for any fixed $n$ and sufficiently large $N$, there exists
an $L^2$-normalized eigenfunction
$\psi_n\in\ker(\mathcal{H}-\lambda_n)$ such that
\begin{equation}
\label{eq:AREFSM_convergence}
\begin{aligned}
    0\leq\lambda_n^N-\lambda_n
    &\lesssim N^{-(2s+2+2r)},\\
    \|\psi_n^N-\psi_n\|_{H^1}
    &\lesssim N^{-(s+1+r)}.
\end{aligned}
\end{equation}
Furthermore, the following super-convergence estimate holds:
\begin{equation}
\label{eq:AREFSM_superconvergence}
    \|\mathcal{P}_N(\psi_n^N-\psi_n)\|_{H^1}
    \lesssim N^{-(s+1+r+b)},
\end{equation}
where $b:=\min\{2,s+1,(s+2-d/2)^{\m}\}$. 
\end{theorem}

\section{Conclusion and Outlook}
\label{sec:conclusion}

In this paper, we developed asymptotic-recovery-enriched Fourier
spectral methods (AREFSM) for the Schr\"odinger eigenvalue problem
with point singularities. By incorporating the high-frequency
asymptotic structure of the eigenfunctions directly into the
Galerkin approximation space, AREFSM dramatically improves the
accuracy of the standard FSM with only a few additional basis
functions. The explicit Fourier representations of the AR functions enable efficient implementation, preserving the
$O(N^d\log N)$ computational complexity per iteration of the
standard FSM for a fixed recovery order.

We established a theoretical framework based on the regularity
spaces induced by the Schr\"odinger operator, providing a systematic
approach to the characterization and construction of AR
spaces. Within this framework, we proved that an admissible
AR space of order $r$ improves the convergence orders
of eigenfunctions in the $H^1$ norm and eigenvalues by $r$ and
$2r$, respectively, while preserving the superconvergence
property of the standard FSM. In particular, for Dirac delta
and Coulomb potentials with smooth backgrounds, the explicit
construction of AR spaces enables arbitrarily high
algebraic convergence orders.

Numerical experiments confirm the theoretical predictions and
demonstrate the effectiveness of AREFSM. For instance, in the
three-dimensional Coulomb problem with $N=32$, incorporating
only four additional basis functions reduces the mean absolute
error of the first eight eigenvalues from $3.01\times10^{-1}$
to $1.32\times10^{-5}$.

An interesting observation is that, for both Dirac delta and
Coulomb potentials, the singular components of the AR functions can be represented as products of a single
AR function $\Phi_0$ and smooth periodic functions.
For a single point singularity, this suggests a natural alternative
recovery strategy
\begin{equation}
    \mathscr{Y}_N
    :=\mathscr{X}_N+\Phi_0\mathscr{X}_N,
\end{equation}
which yields spectral accuracy for smooth background potentials.
However, the growing dimension of the AR space increases
the computational cost of our current implementation to
$O(N^{2d})$ per iteration. Moreover, the increasing near-linear
dependence between the two sets of basis functions leads to
severe ill-conditioning.

Future work will focus on developing an efficient and
well-conditioned implementation of this recovery strategy,
as well as extending the proposed theoretical framework and
numerical method to time-dependent and nonlinear Schr\"odinger
equations with singular potentials\cite{bao2026singular,bao2026projection}.

\section*{Acknowledgments}
This research was supported by the National Natural Science Foundation of China (Nos. 12325112, 12288101) and  the High-performance Computing Platform of Peking University.

\appendix
\section{Proof of Lemma~\ref{lem:operator_regularity}}
\label{app:ae-operator}

We first recall a multiplication estimate for functions in $PSH^{s,r}$,
which will also be used in Appendices~\ref{app:ae-decomposition},~\ref{app:ae-admissibility} and~\ref{app:ae-convergence}.
Throughout the proofs let $s>\max\{d/2-2,-1\}$ and set
\begin{equation}\label{eq:ae-b}
 b=\min\{2,s+1,(s+2-d/2)^{\m}\},\qquad
 \ell=2-b.
\end{equation}
Then $0\leq\ell<2$, $s+\ell\geq1$ and $s+\ell>d/2$.

\begin{lemma}[Lemma 6.2 in \cite{li2026asymptoticrecoveryfourierspectral}]
\label{lem:ae-psh-product}
Let $V\in PSH^{s,r}$,\ $r\in\mathbb N$ and $-1\leq t\leq s+r$.
If $\phi\in H^{t+\ell}$ and $\partial^{\bm\alpha}\phi(\bm0)=0$ for every $|\bm\alpha|<r$, then
\begin{equation}\label{eq:ae-zero-product}
 \|V\phi\|_{H^t}\lesssim \|\phi\|_{H^{t+\ell}},
\end{equation}
where the constant depends on $V$.
\end{lemma}
For $r=0$ we have $PSH^{s,0}=H^s$. Thus we recover
\begin{equation}\label{eq:ae-product}
 \|Vw\|_{H^t}\lesssim \|w\|_{H^{t+\ell}},
 \qquad -1\leq t\leq s.
\end{equation}

\ifdefined\AEProofBreak\AEProofBreak\fi
\begin{proof}[Proof of Lemma~\ref{lem:operator_regularity}]
Fix a sufficiently large $M$ that will be determined later, and denote $\mathcal{H}_M:=\mathcal{H}+M$. For $t\geq 0$ let 
\begin{equation}
 X^t:=  \left\{\phi\in L^2: \|\phi\|_{X^t}<\infty\right\},\qquad 
 \|\phi\|_{X^t}:=\left[\langle\phi,(\mathcal{H}+M)^{t}\phi\rangle\right]^{\frac{1}{2}},
\end{equation}
and $X^{-t}$ its $L^2$-dual. We then establish $X^{s+2}=H^{s+2}$ in three steps.

\smallskip\noindent
\textit{Step 1. Show that $X^t=H^t$ for $|t|\leq1$.}
Taking $t=-1$ into \eqref{eq:ae-product} gives
\[
 |\langle Vu,u\rangle|
 \leq C\|u\|_{H^{1-b}}\|u\|_{H^1}
 \leq \tfrac12\|u\|_{H^1}^2+C_V\|u\|_{L^2}^2.
\]
Indeed, the Sobolev interpolation inequality gives
$\|u\|_{H^{1-b}}\leq\delta\|u\|_{H^1}+C_\delta\|u\|_{L^2}$
for every $\delta>0$, since $b>0$. Thus for $M>C_V+1$, the form
$a(u,v)=\langle u,\mathcal{H}_M v\rangle$
is bounded and coercive on $H^1$. The representation theorem gives
$X^1=D(\mathcal H_M^{1/2})=H^1$ with equivalent norms.
Weighted $L^2$ interpolation now gives
\[
X^t=[L^2,X^1]_t=[L^2,H^1]_t=H^t,\qquad 0\leq t\leq1.
\]
Then duality gives $X^{-t}=H^{-t}$ for $0<t\leq 1$.

\smallskip\noindent
\textit{Step 2. Prove the Sobolev isomorphism}
\begin{equation}\label{eq:ae-l-sobolev}
 \mathcal{H}_M:H^{t+2}\xrightarrow{\ \sim\ }H^t
 \qquad(-1\leq t\leq s).
\end{equation}
Since $\ell<2$, the compact embedding $H^{t+2}\hookrightarrow H^{t+\ell}$
and \eqref{eq:ae-product} make $V:H^{t+2}\to H^t$ compact.
Thus $\mathcal{H}_M$ is a compact perturbation of the isomorphism
$\mathcal{T}_M=-\Delta+M:H^{t+2}\to H^t$ and has Fredholm index zero. Its kernel is trivial by coercivity, since $H^{t+2}\subseteq H^1$.

\smallskip\noindent
\textit{Step 3. Extend $X^t=H^t$ up to $t=s+2$.}
Spectral calculus gives the isomorphism
\begin{equation}\label{eq:ae-shift}
 \mathcal{H}_M:X^{q+2}\longrightarrow X^q,\qquad
 \|\mathcal{H}_M u\|_{X^q}=\|u\|_{X^{q+2}}\quad(q\geq-1).
\end{equation}

Suppose $X^t=H^t$ for some $-1\leq t\leq s$. For each $f\in H^t$,
the inverses in \eqref{eq:ae-l-sobolev} and \eqref{eq:ae-shift}
give the unique weak solution in $H^1$. Hence
\[
 X^{t+2}=\mathcal{H}_M^{-1}X^t
          =\mathcal{H}_M^{-1}H^t=H^{t+2}.
\]
Iterating from $t\in [-1,1]$ yields $\mathscr O_0=X^{s+2}=H^{s+2}$.

It only remains to prove the nesting. Since $\mathscr{O}_j= X^{s+2+j}$, \eqref{eq:ae-shift} with $q=s+j$ gives
\begin{equation}\label{eq:ae-recursion}
 \mathcal{H}_M\mathscr O_j=\mathscr O_{j-2},\qquad
 \|u\|_{\mathscr O_j}=\|\mathcal{H}_M u\|_{\mathscr O_{j-2}}.
\end{equation}
\end{proof}

\par
\ifdim\dimexpr\pagegoal-\pagetotal\relax<6\baselineskip\newpage\fi
\section{Proof of Theorem~\ref{thm:asymptotic_decomposition}}
\label{app:ae-decomposition}

\begin{proof}
For $j=-1,0$, set $\mathscr{Z}_j=H^{s+2+j}$. We first establish that
\begin{equation}\label{eq:ae-image}
    \mathcal{H}_M\mathscr{Z}_j\subseteq\mathscr{Z}_{j-2},
    \qquad 1\leq j\leq r.
\end{equation}
Since the inclusion $\mathcal{T}_M\mathscr{Z}_j
\subseteq\mathscr{Z}_{j-2}$ follows directly from the definition
of $\mathscr{Z}_j$, it suffices to show that, for every
$\phi\in\mathscr{Z}_j$, we have $V\phi\in H^{s+j}$ and,
for $j\geq 3$,
\begin{equation}\label{eq:ae-vanishing}
    \partial^{\bm{\alpha}}(V\phi)(\bm{0})=0,
    \qquad |\bm{\alpha}|<j-2.
\end{equation}

Applying \eqref{eq:ae-zero-product} with $t=s+j$ yields
\begin{equation}\label{eq:ae-compact-product}
    \|V\phi\|_{H^{s+j}}
    \lesssim \|\phi\|_{H^{s+j+\ell}},
    \qquad \phi\in\mathscr{Z}_j.
\end{equation}
Since $\ell<2$, the embedding
$\mathscr{Z}_j\hookrightarrow H^{s+j+\ell}$ is compact.
Together with \eqref{eq:ae-compact-product}, this implies that
$V:\mathscr{Z}_j\to H^{s+j}$ is compact.
Then it remains to verify \eqref{eq:ae-vanishing}.
Let $j\geq 3$ and $\phi\in\mathscr{Z}_j$.
Since $s+2>d/2$, the Sobolev embedding theorem gives
\begin{equation}
    \phi\in H^{s+2+j}\hookrightarrow C^j,
    \qquad
    V\phi\in H^{s+j}\hookrightarrow C^{j-3}.
\end{equation}
Moreover, $V\in PSH^{s,r}$ implies that, locally near the origin,
\begin{equation}
    |\bm{x}|^2V\in H_{\mathrm{loc}}^{s+2}
    \hookrightarrow C^0.
\end{equation}
By Taylor's theorem and the vanishing conditions defining
$\mathscr{Z}_j$, we have
$\phi(\bm{x})=O(|\bm{x}|^j)$ as $\bm{x}\to\bm{0}$.
Consequently,
\begin{equation}
    |(V\phi)(\bm{x})|
    =
    \bigl||\bm{x}|^2V(\bm{x})\bigr|
    \frac{|\phi(\bm{x})|}{|\bm{x}|^2}
    \lesssim |\bm{x}|^{j-2},
    \qquad 0<|\bm{x}|\ll 1.
\end{equation}
Since $V\phi\in C^{j-3}$, the application of Taylor's
theorem yields \eqref{eq:ae-vanishing} and hence \eqref{eq:ae-image}.

We next establish that
\begin{equation}\label{eq:ae-codimension}
    \mathscr{Z}_j\subseteq\mathscr{O}_j,
    \qquad
    \dim(\mathscr{O}_j/\mathscr{Z}_j)=n_j,
    \qquad 1\leq j\leq r,
\end{equation}
where
\[
    n_j:=\#\{\bm{\alpha}\in\mathbb{N}^d:
    |\bm{\alpha}|<j\}
    =\binom{j+d-1}{d},
\]
with the convention $n_{-1}=n_0=0$.

We proceed by induction on $j$. Lemma~\ref{lem:operator_regularity}
and interpolation yield
\[
    \mathscr{O}_{-1}=H^{s+1}=\mathscr{Z}_{-1},
    \qquad
    \mathscr{O}_0=H^{s+2}=\mathscr{Z}_0,
\]
with equivalent norms. Thus, \eqref{eq:ae-codimension} holds
for $j=-1,0$. Now,
suppose that \eqref{eq:ae-codimension} holds for $j-2$.
By \eqref{eq:ae-image} and the induction hypothesis, we have
\[
    \mathcal{H}_M\mathscr{Z}_j
    \subseteq\mathscr{Z}_{j-2}
    \subseteq\mathscr{O}_{j-2}.
\]
Since $\mathcal{H}_M:\mathscr{O}_j\to\mathscr{O}_{j-2}$
is an isometric isomorphism, it follows that
$\mathscr{Z}_j\subseteq\mathscr{O}_j$.

To determine the codimension, observe that the $n_j$ vanishing
conditions defining $\mathscr{Z}_j$ are continuous and linearly
independent on $H^{s+2+j}$. Consequently,
\begin{equation}
    \operatorname{codim}_{H^{s+2+j}}\mathscr{Z}_j=n_j.
\end{equation}
Since $\mathcal{T}_M:H^{s+2+j}\to H^{s+j}$ is an isomorphism,
its restriction to $\mathscr{Z}_j$ is a Fredholm operator
of index $-n_j$. By the compactness of
$V:\mathscr{Z}_j\to H^{s+j}$ established above and the
invariance of the Fredholm index under compact perturbations,
we obtain
\begin{equation}
    \operatorname{ind}
    (\mathcal{H}_M:\mathscr{Z}_j\to H^{s+j})
    =
    \operatorname{ind}
    (\mathcal{T}_M:\mathscr{Z}_j\to H^{s+j})
    =-n_j.
\end{equation}
The injectivity of $\mathcal{H}_M$ therefore implies
$
    \operatorname{codim}_{H^{s+j}}
    (\mathcal{H}_M\mathscr{Z}_j)=n_j.
$
Combining this identity with the inclusions
$
    \mathcal{H}_M\mathscr{Z}_j
    \subseteq\mathscr{Z}_{j-2}
    \subseteq H^{s+j}
$
gives
\begin{equation}
    \dim(\mathscr{Z}_{j-2}/\mathcal{H}_M\mathscr{Z}_j)
    =n_j-n_{j-2}.
\end{equation}
Finally, using the induction hypothesis, we conclude that
\begin{equation}
\begin{aligned}
    \dim(\mathscr{O}_j/\mathscr{Z}_j)
    &=\dim(\mathscr{O}_{j-2}/\mathcal{H}_M\mathscr{Z}_j)\\
    &=\dim(\mathscr{O}_{j-2}/\mathscr{Z}_{j-2})
    +\dim(\mathscr{Z}_{j-2}/\mathcal{H}_M\mathscr{Z}_j)\\
    &=n_{j-2}+(n_j-n_{j-2})=n_j.
\end{aligned}
\end{equation}

By \eqref{eq:ae-codimension}, $\mathscr{Z}_r$ has finite
codimension $n_r$ in $\mathscr{O}_r$. Hence, there exists a
finite-dimensional subspace
$\widetilde{\mathscr{A}}_r\subseteq\mathscr{O}_r$ such that
\begin{equation}
    \mathscr{O}_r=\widetilde{\mathscr{A}}_r\oplus\mathscr{Z}_r,
    \qquad
    \dim\widetilde{\mathscr{A}}_r
    =n_r=\binom{r+d-1}{d}.
\end{equation}
This establishes the existence of the AR space
$\widetilde{\mathscr{A}}_r$.
\end{proof}

\section{Proof of Lemma~\ref{thm:admissibility}}
\label{app:ae-admissibility}

\begin{proof}Fix the target order $r$. Since
$\mathcal{T}_M^{-1}H^{s+r}=H^{s+2+r}$, applying
$\mathcal{T}_M^{-1}$ separately to the two summands in the
hypothesis yields
\begin{equation}\label{eq:ae-closure-G}
    \mathcal{T}_M^{-1}\mathscr{A}_r
    \subseteq\mathscr{A}_r+H^{s+2+r},
    \qquad
    \mathcal{T}_M^{-1}V(\mathscr{A}_r+C^\infty)
    \subseteq\mathscr{A}_r+H^{s+2+r}.
\end{equation}

With $\mathscr{A}_r$ fixed, we prove by induction on $j$ that
\begin{equation}\label{eq:ae-intermediate}
    \mathscr{O}_j\subseteq\mathscr{A}_r+H^{s+2+j},
    \qquad -1\leq j\leq r.
\end{equation}
The cases $j=-1,0$ follow immediately from
Lemma~\ref{lem:operator_regularity} and interpolation.

Suppose that \eqref{eq:ae-intermediate} holds for $j-1$ and $j-2$.
For any $\psi\in\mathscr{O}_j$, the induction hypothesis and
\eqref{eq:ae-closure-G} give
\begin{equation}\label{eq:ae-RHS}
    \mathcal{T}_M^{-1}\mathcal{H}_M\psi
    \in\mathcal{T}_M^{-1}\mathscr{O}_{j-2}
    \subseteq\mathcal{T}_M^{-1}\mathscr{A}_r+H^{s+2+j}
    \subseteq\mathscr{A}_r+H^{s+2+j}.
\end{equation}
Moreover, since $\mathscr{O}_j\subseteq\mathscr{O}_{j-1}$,
we have $\psi\in\mathscr{A}_r+H^{s+1+j}$.
It remains to gain one additional order of Sobolev regularity
in the remainder.

To this end, suppose that $\psi\in\mathscr{A}_r+H^{t+2}$
for some $s+j-1\leq t<s+j$.
Since $H^{t+2}\hookrightarrow C^{j-1}$, subtracting a localized
Taylor polynomial of degree $j-1$ from the regular remainder
gives a decomposition
\[
    \psi=\phi+w,
    \qquad
    \phi\in\mathscr{A}_r+C^\infty,\quad
    w\in H^{t+2},\quad
    \partial^{\bm{\alpha}}w(\bm{0})=0
    \quad (|\bm{\alpha}|<j).
\]
Setting $t'=\min\{t+2-\ell,s+j\}$ and applying
\eqref{eq:ae-zero-product}, we obtain
\[
    \|Vw\|_{H^{t'}}
    \lesssim\|w\|_{H^{t'+\ell}}
    \lesssim\|w\|_{H^{t+2}}.
\]
Consequently, by \eqref{eq:ae-closure-G} and \eqref{eq:ae-RHS},
\begin{equation}
\begin{aligned}
    \psi
    &=\mathcal{T}_M^{-1}\mathcal{H}_M\psi
      -\mathcal{T}_M^{-1}V\phi
      -\mathcal{T}_M^{-1}Vw\\
    &\in\mathscr{A}_r+H^{t'+2}.
\end{aligned}
\end{equation}
Since $\ell<2$, iterating this argument starting from $t=s+j-1$
yields $\psi\in\mathscr{A}_r+H^{s+2+j}$ after finitely many steps.
This completes the induction.
\end{proof}

\section{Proof of Lemma~\ref{lem:enriched_approximation}}
\label{app:ae-approximation}
\begin{proof}
Without loss of generality, we may assume that
$\mathscr{A}_r\cap H^{s+2+r}=\{0\}$.
Otherwise, we replace $\mathscr{A}_r$ by a linear complement of
$\mathscr{A}_r\cap H^{s+2+r}$ in $\mathscr{A}_r$.
This preserves admissibility and can only reduce the approximation
space.

By the admissibility of $\mathscr{A}_r$, every
$\psi\in\mathscr{O}_r$ admits a unique decomposition
\begin{equation}
    \psi=\phi+w,
    \qquad \phi\in\mathscr{A}_r,\quad w\in H^{s+2+r}.
\end{equation}
Since $\mathscr{A}_r$ is finite-dimensional, the linear map
$\psi\mapsto w$ has a closed graph, given by
\[
    \{(\psi,w)\in\mathscr{O}_r\times H^{s+2+r}:
    \psi-w\in\mathscr{A}_r\}.
\]
Indeed, let $\psi_n\to\psi$ in $\mathscr{O}_r$ and $w_n\to w$
in $H^{s+2+r}$ with $\psi_n-w_n\in\mathscr{A}_r$.
Then $\psi_n-w_n\to\psi-w$ in $H^{s+2}$ since $\mathscr{O}_r\subseteq H^{s+2}$, which implies
$\psi-w\in\mathscr{A}_r$ by the closedness of $\mathscr{A}_r$.
The closed graph theorem therefore yields
\begin{equation}\label{eq:ae-stable-decomposition}
    \|w\|_{H^{s+2+r}}\lesssim\|\psi\|_{\mathscr{O}_r}.
\end{equation}

Taking $\varphi_N=\phi+\mathcal{P}_Nw\in\mathscr{Y}_{N,r}$
and applying the standard Fourier approximation estimate,
we obtain
\begin{equation}
\begin{aligned}
    \inf_{\varphi_N\in\mathscr{Y}_{N,r}}
    \|\psi-\varphi_N\|_{H^1}
    &\leq \|\mathcal{P}_N^\perp w\|_{H^1}\\
    &\lesssim N^{-(s+1+r)}\|w\|_{H^{s+2+r}}\\
    &\lesssim N^{-(s+1+r)}\|\psi\|_{\mathscr{O}_r},
\end{aligned}
\end{equation}
where the last inequality follows from
\eqref{eq:ae-stable-decomposition}.
\end{proof}

\section{Proof of Theorem~\ref{thm:AREFSM_convergence}}
\label{app:ae-convergence}

\begin{proof}
The Galerkin eigenpair $(\lambda_n^N,\psi_n^N)$ satisfies
\begin{equation}\label{eq:ae-galerkin}
    \langle v_N,(\mathcal H-\lambda_n)\psi_n^N\rangle
    =(\lambda_n^N-\lambda_n)\langle v_N,\psi_n^N\rangle,
    \qquad \forall\,v_N\in\mathscr Y_{N,r}.
\end{equation}
Let $\Pi$ be the $L^2$-orthogonal projection onto
$\ker(\mathcal H-\lambda_n)$ and set
$e_N=(I-\Pi)\psi_n^N$ and $\delta_N=\lambda_n^N-\lambda_n$.
Since $\mathscr X_N\subseteq\mathscr Y_{N,r}\subseteq H^1$,
the min--max principle and the density of the Fourier spaces
in $H^1$ imply that $0\leq\delta_N\to0$.

\smallskip\noindent
\emph{Step 1. Estimate of the projected error.}
By Step~1 of Appendix~\ref{app:ae-operator}, $X^t=H^t$ with
equivalent norms for $|t|\leq1$. The operator
$\mathcal H-\lambda_n+\Pi$ acts as the identity on
$\ker(\mathcal H-\lambda_n)$, while the spectral gap at
$\lambda_n$ gives
\[
    \sup_{\lambda_k\neq\lambda_n}
    \frac{\lambda_k+M}{|\lambda_k-\lambda_n|}<\infty.
\]
Expanding in an orthonormal eigenbasis of $\mathcal H$, we obtain
\begin{equation}\label{eq:ae-gap-bound}
    \|v\|_{H^1}
    \lesssim \|v\|_{X^1}
    \lesssim \|(\mathcal H-\lambda_n+\Pi)v\|_{X^{-1}}
    \lesssim \|(\mathcal H-\lambda_n+\Pi)v\|_{H^{-1}}.
\end{equation}

Since $(\mathcal H-\lambda_n)\Pi\psi_n^N=0$ and $\Pi e_N=0$,
testing \eqref{eq:ae-galerkin} with $v_N\in\mathscr X_N$ yields
\[
    \mathcal P_N(\mathcal H-\lambda_n+\Pi)e_N
    =\delta_N\mathcal P_N\psi_n^N.
\]
Using the commutativity of $\mathcal T$ and $\mathcal P_N$,
we deduce that
\begin{equation}\label{eq:ae-projected-residual}
\begin{aligned}
    (\mathcal H-\lambda_n+\Pi)\mathcal P_N e_N
    &=\delta_N\mathcal P_N\psi_n^N
      +\mathcal P_N^\perp(V+\Pi)e_N\\
    &\quad -(V+\Pi)\mathcal P_N^\perp e_N.
\end{aligned}
\end{equation}

Since $-1\leq b-1\leq s$, we may apply \eqref{eq:ae-product}
with $t=b-1$ and $t=-1$. The same estimate holds for $\Pi$ at
both exponents, since $\Pi$ is bounded on $X^t=H^t$ for $|t|\leq1$.
Using $\ell=2-b$ and the Fourier truncation estimates, we obtain
\[
\begin{aligned}
    \|\mathcal P_N^\perp(V+\Pi)e_N\|_{H^{-1}}
    &\lesssim N^{-b}\|(V+\Pi)e_N\|_{H^{b-1}}
     \lesssim N^{-b}\|e_N\|_{H^1},\\
    \|(V+\Pi)\mathcal P_N^\perp e_N\|_{H^{-1}}
    &\lesssim \|\mathcal P_N^\perp e_N\|_{H^{1-b}}
     \lesssim N^{-b}\|e_N\|_{H^1}.
\end{aligned}
\]
Combining these bounds with \eqref{eq:ae-gap-bound}
and \eqref{eq:ae-projected-residual} gives
\begin{equation}\label{eq:ae-low-mode-bound}
    \|\mathcal P_N e_N\|_{H^1}
    \lesssim \delta_N+N^{-b}\|e_N\|_{H^1}.
\end{equation}

\smallskip\noindent
\emph{Step 2. Convergence and superconvergence.}
By \eqref{eq:ae-low-mode-bound},
\[
    \|e_N\|_{L^2}
    \leq \|\mathcal P_N e_N\|_{L^2}
        +\|\mathcal P_N^\perp e_N\|_{L^2}
    \lesssim \delta_N+(N^{-b}+N^{-1})\|e_N\|_{H^1}.
\]
Taking $v_N=\psi_n^N$ in \eqref{eq:ae-galerkin} and using
$(\mathcal H-\lambda_n)\Pi\psi_n^N=0$, we obtain
$\langle e_N,(\mathcal H-\lambda_n)e_N\rangle=\delta_N$.
By coercivity from Step~1 of Appendix~\ref{app:ae-operator},
\[
\begin{aligned}
    \|e_N\|_{H^1}^2
    &\lesssim \langle e_N,\mathcal H_M e_N\rangle
     =\delta_N+(\lambda_n+M)\|e_N\|_{L^2}^2\\
    &\lesssim \delta_N+\delta_N^2
     +(N^{-2b}+N^{-2})\|e_N\|_{H^1}^2.
\end{aligned}
\]
Since $b>0$ and $\delta_N\to0$, absorbing the last term for
sufficiently large $N$ gives
\begin{equation}\label{eq:ae-energy-bound}
    \|e_N\|_{H^1}\lesssim\delta_N^{1/2}\to0.
\end{equation}

Since $\|\Pi\psi_n^N\|_{\mathscr O_r}
\leq(\lambda_n+M)^{(s+2+r)/2}$,
Lemma~\ref{lem:enriched_approximation} provides
$\varphi_N\in\mathscr Y_{N,r}$ such that
\[
    \|\varphi_N-\Pi\psi_n^N\|_{H^1}
    \lesssim N^{-(s+1+r)}.
\]
Together with \eqref{eq:ae-energy-bound}, this implies that
$\|\varphi_N-\psi_n^N\|_{L^2}\to0$ and hence
$\langle\varphi_N,\psi_n^N\rangle\to1$.
Taking $v_N=\varphi_N$ in \eqref{eq:ae-galerkin} and using
self-adjointness, we obtain
\[
\begin{aligned}
    \delta_N
    &\lesssim \delta_N|\langle\varphi_N,\psi_n^N\rangle|
     =|\langle\varphi_N,(\mathcal H-\lambda_n)e_N\rangle|\\
    &=|\langle\varphi_N-\Pi\psi_n^N,(\mathcal H-\lambda_n)e_N\rangle|\\
    &\lesssim N^{-(s+1+r)}\|e_N\|_{H^1}
     \lesssim N^{-(s+1+r)}\delta_N^{1/2}.
\end{aligned}
\]
Consequently,
\[
    \|e_N\|_{H^1}\lesssim\delta_N^{1/2}\lesssim N^{-(s+1+r)}.
\]
Substituting these bounds into \eqref{eq:ae-low-mode-bound}
and using $b\leq s+1+r$, we conclude that
\[
    \|\mathcal P_N e_N\|_{H^1}
    \lesssim N^{-2(s+1+r)}+N^{-(s+1+r+b)}
    \lesssim N^{-(s+1+r+b)}.
\]
Finally, set $c_N=\|\Pi\psi_n^N\|_{L^2}$. Orthogonality gives
$1-c_N^2=\|e_N\|_{L^2}^2$, so $c_N\to1$. For sufficiently large
$N$, take $\psi_n=c_N^{-1}\Pi\psi_n^N$. Since all norms on the
fixed eigenspace are equivalent,
\[
  \|\psi_n-\Pi\psi_n^N\|_{H^1}
  \lesssim 1-c_N \leq \|e_N\|_{L^2}^2
  \lesssim N^{-2(s+1+r)}.
\]
As $b\leq s+1+r$, this normalization preserves both
\eqref{eq:AREFSM_convergence} and \eqref{eq:AREFSM_superconvergence}.
\end{proof}

\section{Admissibility of the Dirac delta and Coulomb spaces}
\label{app:ae-model-check}

We verify \eqref{eq:admissibl} of Lemma~\ref{thm:admissibility}
for the two constructions in Section~\ref{sec:ae-spaces}.
Assume $W\in H^{s+r}$, with $s=(-0.5)^{\m}$ for $d=1$ and
$s=(0.5)^{\m}$ for $d=3$. Let $\chi$ be a smooth cutoff function
supported in a coordinate neighborhood of the origin and equal
to one near the origin.

We first establish that
\begin{equation}\label{eq:ae-model-polynomial}
\mathscr A_r+H^{s+2+r}=
\begin{cases}
\operatorname{span}\{\chi|x|x^j:0\leq j<r,\ j\neq1\}
    +H^{s+2+r}, & d=1,\\
\operatorname{span}\{\chi|\bm x|\bm x^{\bm\alpha}:
    |\bm\alpha|<r\}+H^{s+2+r}, & d=3.
\end{cases}
\end{equation}

In one dimension, \eqref{eq:ae-delta-real} directly gives
$\Phi_0+2\pi^2\chi|x|\in C^\infty$.
In three dimensions, the Fourier representations yield
\[
    -\Delta V_{\mathrm{Coulomb}}=-4\pi(\delta_0-1),
    \qquad
    \Delta^2\Phi_0=16\pi^4(\delta_0-1).
\]
Since $-\Delta|\bm x|^{-1}=4\pi\delta_0$ and
$\Delta^2|\bm x|=-8\pi\delta_0$, elliptic regularity implies
\begin{equation}\label{eq:ae-model-cusp}
    V_{\mathrm{Coulomb}}+\frac{\chi}{|\bm x|}\in C^\infty,
    \qquad
    \Phi_0+2\pi^3\chi|\bm x|\in C^\infty.
\end{equation}

In both cases, $\chi|\bm x|\in PSH^{s+2,r}$.
By Lemma~\ref{lem:ae-psh-product}, replacing each sine product
by its Taylor polynomial of degree $r-1$ introduces a remainder
in $H^{s+2+r}$ after multiplication by $\chi|\bm x|$.
Moreover, since
\[
    S_{\bm\alpha}(\bm x)
    =(2\pi)^{|\bm\alpha|}\bm x^{\bm\alpha}
    +O(|\bm x|^{|\bm\alpha|+2}),
\]
these Taylor polynomials form a triangular basis of the
corresponding polynomial space. In one dimension, $S_0=1$
and $S_j'(0)=0$ for $j\geq2$, so the linear monomial is
excluded. This proves \eqref{eq:ae-model-polynomial}.

Let $f\in\mathscr A_r+V(\mathscr A_r+C^\infty)$.
By \eqref{eq:ae-model-polynomial} and Sobolev multiplication,
we can write
\begin{equation}
    f=
    \begin{cases}
        c\delta_0+\chi|x|w+v, & d=1,\\[4pt]
        \displaystyle\frac{\chi}{|\bm x|}
        \bigl(g+|\bm x|^2w\bigr)+v, & d=3,
    \end{cases}
\end{equation}
where $v,w\in H^{s+r}$ and $g\in H^{s+2+r}$.
Here we used $\delta_0 u=u(0)\delta_0$ in one dimension
and the cancellation of $|\bm x|^{-1}$ with $|\bm x|$
in three dimensions.

For $r\geq3$, applying Lemma~\ref{lem:ae-psh-product}
with $\chi|\bm x|\in PSH^{s+2,r}$ allows us to replace
$w$ by its Taylor polynomial of degree $r-3$ modulo an
$H^{s+r}$ contribution to $f$. For $r\leq2$,
$\chi|\bm x|w\in H^{s+r}$ follows directly from Sobolev
multiplication. Similarly, since
$\chi/|\bm x|\in PSH^{s,r}$ in three dimensions, we may
replace $g$ by its Taylor polynomial of degree $r-1$.
Absorbing the remainders into $v$, we obtain
\begin{equation}\label{eq:ae-model-singular}
    f=
    \begin{cases}
        \displaystyle c\delta_0+\chi|x|
        \sum_{j=0}^{r-3}c_jx^j+v, & d=1,\\[8pt]
        \displaystyle\frac{\chi}{|\bm x|}
        \sum_{|\bm\alpha|<r}c_{\bm\alpha}\bm x^{\bm\alpha}+v,
        & d=3,
    \end{cases}
    \qquad v\in H^{s+r},
\end{equation}
where an empty sum is understood to be zero.

It remains to show that $(\mathcal T+M)\mathscr A_r$
generates all the singular terms in \eqref{eq:ae-model-singular}
modulo $H^{s+r}$. By \eqref{eq:ae-model-polynomial}, we may
apply $\mathcal T+M$ directly to the localized monomials.
In one dimension, we have
\[
    (|x|)''=2\delta_0,\qquad
    (|x|x^j)''=j(j+1)|x|x^{j-2},\quad j\geq2.
\]
In three dimensions, for any polynomial $P$,
\[
    \Delta(|\bm x|P)
    =\frac{2P+2\bm x\cdot\nabla P+|\bm x|^2\Delta P}
    {|\bm x|}.
\]
Consequently, every element of $(\mathcal T+M)\mathscr A_r$
admits the representation \eqref{eq:ae-model-singular},
since derivatives of $\chi$ contribute only smooth terms
and the higher-order terms arising from multiplication by $M$
belong to $H^{s+r}$.

Finally, the localized monomials in
\eqref{eq:ae-model-polynomial} are linearly independent
modulo $H^{s+2+r}$. Indeed, $H^{s+2+r}\hookrightarrow C^r$,
whereas $\chi|\bm x|P$ fails to belong to $C^r$ for every
nonzero polynomial $P$ of degree less than $r$.
Since 
\(
    (\mathcal T+M)^{-1}H^{s+r}=H^{s+2+r},
\)
their images under $\mathcal T+M$ remain linearly independent
modulo $H^{s+r}$. Their number coincides with the number of
singular terms in \eqref{eq:ae-model-singular}, namely
$1+\max\{r-2,0\}$ for $d=1$ and $\binom{r+2}{3}$ for $d=3$.
It follows that
\[
    \mathscr A_r+V(\mathscr A_r+C^\infty)
    \subseteq(\mathcal T+M)\mathscr A_r+H^{s+r},
\]
which completes the proof.

\bibliographystyle{siamplain}
\bibliography{AREFSM-references-print}
\end{document}